\documentclass[11pt,reqno]{amsart}
\usepackage[letterpaper,margin=1.13in,headheight=15pt,headsep=18pt]{geometry}
\usepackage{amssymb}
\usepackage{graphicx}
\newcommand{\Filt}{\mathcal D}
\newcommand{\run}[1]{\subsection*{Running example. #1}}

\usepackage[bookmarksnumbered,hidelinks,pdfauthor={},pdftitle={Signed trace residues and cyclotomic sparsity below the smallest Pisot number}]{hyperref}
\newtheorem{theorem}{Theorem}[section]
\newtheorem{lemma}[theorem]{Lemma}
\newtheorem{prop}[theorem]{Proposition}
\newtheorem{cor}[theorem]{Corollary}
\theoremstyle{definition}
\newtheorem{example}[theorem]{Example}
\newtheorem{definition}[theorem]{Definition}
\newtheorem{remark}[theorem]{Remark}
\numberwithin{equation}{section}
\newcommand{\Z}{\mathbb Z}
\newcommand{\T}{\mathbb T}
\newcommand{\R}{\mathbb R}
\newcommand{\Q}{\mathbb Q}
\newcommand{\C}{\mathbb C}
\DeclareMathOperator{\supp}{supp}
\allowdisplaybreaks[2]
\title[Signed trace residues and cyclotomic sparsity]{Signed trace residues and cyclotomic sparsity\\ below the smallest Pisot number}
\author{Daniel Rubin}
\email{dan@basis-zk.com}
\date{December 24, 2026}
\begin{document}
\begin{abstract}
Let $\rho$ be the smallest Pisot number. We characterize uniformly tame families of Salem numbers $1<\alpha<\rho$ in the sense of T.~A. Salem. Tameness asks for an integral sequence $A\alpha^j+\widehat\mu(j)$ on the nonnegative integers, with $A$ real and nonzero and with $|A|$ and the variation of the circle measure $\mu$ uniformly bounded. We prove that this is equivalent both to bounded coefficient length of a cyclotomic multiple of the minimal polynomial and to a bound on the leading coefficient of a strict integral interlacer of the minimal trace polynomial. Signed residues of bounded total variation with arbitrarily many auxiliary cyclotomic trace factors give the same families. A common multiplier $(1-z^L)^a$ suffices for each such family, and $\rho-\alpha$ decays at least exponentially in the degree.

For each fixed bound on the number of terms or the coefficient length of the multiple, we describe the entire class up to finitely many exceptions. It is a finite union of families obtained by specializing two-variable polynomials at $(z,z^n)$ for all sufficiently large $n$. The cyclotomic corrections are eventually periodic, as are the minimum support size and minimum coefficient length. On each family the degree is a rational multiple of $-\log_\alpha|\alpha^3-\alpha-1|$, plus a periodic offset and an error tending to zero. The proof uses Hankel determinants indexed by an ordered group.
\end{abstract}
\maketitle
\section{Introduction}

A strict interlacer of a real-rooted polynomial places one root in each gap between consecutive roots. When the coefficients must be integers, the least possible positive leading coefficient measures the cost of this constraint. We study this cost for the trace polynomials of Salem numbers. Can one bound it by allowing signed residues, or by adjoining arbitrarily many auxiliary roots? We relate these questions to the number of nonzero coefficients that remain after multiplying a Salem polynomial by cyclotomic factors.

Throughout, \emph{integral} means having integer coefficients. We write $[x^k]F$ for the coefficient of $x^k$ in $F$. The reversal of a polynomial $F$ of degree $m$ is $z^m F(1/z)$.

A \emph{Salem number} is a real algebraic integer $\alpha>1$ whose other conjugates have modulus at most one, with at least one of modulus one. Its monic minimal polynomial $S$ is reciprocal, meaning that $S(z)=z^{\deg S}S(1/z)$, by the following argument. Complex conjugation gives a root shared with the reversal. Irreducibility makes the two polynomials proportional, and evaluation at $1$ fixes the scalar since $S(1)\ne0$. Thus its roots off the unit circle are $\alpha$ and $\alpha^{-1}$. Pairing inverse roots gives
\[
 D=\deg S=2d,\qquad S(z)=z^d g(z+z^{-1}).
\]
The \emph{trace polynomial} $g$ is monic and integral, by the recurrence for $z^j+z^{-j}$, and irreducible by that of $S$. One root $\beta=\alpha+\alpha^{-1}$ exceeds $2$ and all others are in $(-2,2)$.

A \emph{Pisot number} is a real algebraic integer greater than one whose other conjugates have modulus strictly less than one. By Siegel's theorem \cite{Siegel}, the smallest Pisot number is $\rho=1.324717957\ldots$, also known as the plastic constant. Throughout we use
\[
 P(X)=X^3-X-1,\qquad P(\rho)=0,\qquad Q(X)=X^3P(1/X)=1-X^2-X^3 .
\]
The two nonreal roots of $P$ have modulus $\rho^{-1/2}$. Our main result concerns the open interval $1<\alpha<\rho$.

\subsection{Residues and support}
A cyclotomic polynomial is the minimal polynomial of a root of unity over $\Q$. A cyclotomic trace factor is the minimal polynomial of $\zeta+\zeta^{-1}$ for a root of unity $\zeta$. We include $x-2$ and $x+2$. Let $c$ be a product of distinct such factors. Its roots are the \emph{auxiliary nodes}. An empty product equals one. As $g$ is irreducible and has a root greater than $2$, it is coprime to $c$. Thus $G=gc$ has simple real roots. Put $n=\deg G$.

For $h\in\Z[x]$ with $\deg h<n$ and $g\nmid h$, write
\[
 \frac{h(x)}{G(x)}=\sum_{G(y)=0}\frac{w_y}{x-y},\qquad
 w_y=\frac{h(y)}{G'(y)},\qquad M_G(h)=\sum_{G(y)=0}|w_y|.
\]
We call such a pair $(c,h)$ admissible. The condition $g\nmid h$ says exactly that $w_\beta\ne0$. We call $M_G(h)$ the total variation of the residues. We call $w_\beta$ the exterior residue. The signed sum of all residues is $[x^{n-1}]h$, by expansion at infinity. In particular the signed sum alone gives no control, as $h=1$ illustrates.

A \emph{strict interlacer} has degree $n-1$ and one root in each open interval between consecutive roots of $G$. All $w_y$ are strictly positive precisely when $h$ is a strict interlacer with positive leading coefficient. Indeed $G'$ alternates sign on the ordered roots and is positive at the largest. In this case $M_G(h)$ equals the leading coefficient. Define
\[
\begin{array}{ll}
 \sigma(g)=\inf_h M_g(h), &\sigma_*(g)=\inf_{c,h} M_{gc}(h),\\
 \tau(g)=\min_{h:\,w_y>0\ \forall y}M_g(h),&
 \tau_*(g)=\min_{c,h:\,w_y>0\ \forall y}M_{gc}(h).
\end{array}
\]
Here the same admissibility conditions hold in all four expressions. The positive costs are positive integers and $g'$ gives $\tau(g)\le d$.

On the circle side, a \emph{cyclotomic product} $C$ may include repeated factors and may equal $1$. For a Laurent polynomial $F=\sum_j F_jz^j$, let $\supp F=\{j:F_j\ne0\}$ and let $\|F\|_p$ denote the $\ell^p$ norm of its coefficients, also in several variables. Define
\[
 \kappa(S)=\min_C\#\supp(SC).
\]
The coefficient height is $\|F\|_\infty$ and the absolute coefficient sum is $\|F\|_1$. A bound on support size counts terms and allows their exponents to grow. There is no degree constraint on either auxiliary polynomial $c$ or $C$. Following McKee and Smyth \cite{short}, we call $\|F\|_1$ the \emph{length} of $F$ and define the \emph{shortness} of $\alpha$ by
\[
 \ell(S)=\min_C\|SC\|_1 .
\]
Thus $\kappa$ counts terms without regard to their sizes, whereas $\ell$ counts each term with the absolute value of its coefficient.

\subsection{Tameness and the boundedness theorem}
Write $\T$ for the unit circle. For a finite complex Borel measure $\mu$ on $\T$ put $\|\mu\|=|\mu|(\T)$ and $\widehat\mu(j)=\int z^j\,d\mu(z)$. Following T.~A. Salem \cite[Definition 6]{TAS}, we call $\alpha$ \emph{$B$-tame} if there are a real $A$ and such a measure $\mu$ with
\begin{equation}\label{tame}
 0<|A|\le B,\qquad \|\mu\|\le B,\qquad
 b_j=A\alpha^j+\widehat\mu(j)\in\Z\quad(j\ge0).
\end{equation}
Inverting the circle reconciles the two moment conventions. A family is \emph{uniformly tame} if one $B$ works for every member. We impose no uniform lower bound on $|A|$.

The trace conditions enter this definition through the identities
\[
 C_j(z+z^{-1})=z^j+z^{-j}\qquad (j\ge0).
\]
The polynomials $C_j$ have integral coefficients. Summing their values against the residues gives integers. The two lifts of $\beta$ contribute $w_\beta\alpha^j+w_\beta\alpha^{-j}$, and the decaying term can be included in the circle measure. We give the details in Section~2. The converse question is how to recover positive residues on the original trace polynomial from an arbitrary witness in \eqref{tame}.

\begin{theorem}\label{main}\renewcommand{\labelenumi}{\textup{(\arabic{enumi})}}
Let $\mathcal F$ be any family of minimal Salem polynomials with $1<\alpha<\rho$. The following conditions are equivalent.
\begin{enumerate}
\item The corresponding Salem numbers are uniformly tame.
\item The signed residue masses $\sigma_*(g)$ are bounded.
\item The signed residue masses $\sigma(g)$ are bounded.
\item The positive costs $\tau_*(g)$ are bounded.
\item The positive costs $\tau(g)$ are bounded.
\item The support sizes $\kappa(S)$ are bounded.
\item The shortness $\ell(S)$ is bounded.
\item For some fixed positive integers $L,a$, the lengths $\|(1-z^L)^a S\|_1$ are bounded.
\end{enumerate}

For every family satisfying these conditions and every $\epsilon>0$, only finitely many members have $\alpha\le\rho-\epsilon$. Put
\[
 N(\alpha)=\frac{-\log|P(\alpha)|}{\log\alpha}.
\]
If $B$ is a common bound in any one of these conditions, then $D\le K_B N(\alpha)$ with $K_B$ independent of the family and the degree. In the last condition $B$ bounds the lengths, independently of the choice of $L,a$.
\end{theorem}

We write $N=N(\alpha)>0$ since $-1<P(\alpha)<0$. The equivalence concerns bounds on families. For example, for every $B$ there is a finite $T(B)$ such that $\sigma_*(g)\le B$ implies $\tau(g)\le T(B)$ in every degree. We give no effective formula for $T$ and make no claim of equality of the minima. The theorem implies $\rho-\alpha\ll_{\mathcal F}\exp(-c_{\mathcal F}D)$ with $c_{\mathcal F}>0$. Uniform tameness below $\rho$ would imply a uniform gap above one for all Salem numbers. We do not prove uniform tameness on the full interval.

\subsection{Finite representation}
The second theorem describes all the polynomials satisfying a fixed bound in (6) or (7). We call a Laurent polynomial $H$ \emph{eligible} if it is irreducible in $\Z[X^{\pm1},Y^{\pm1}]$, has the form
\begin{equation}\label{formH}
 H(X,Y)=P(X)Y^r+\sum_{j=1}^r B_j(X)Y^{r-j},
 \qquad B_r(X)=\epsilon X^uQ(X),
\end{equation}
where $r\ge1$, $u\in\Z$ and $\epsilon=\pm1$, and if for every $|X|=1$ all the roots in $Y$ have modulus one. Put
\[
 k=k(H)=\min\{j\ge1:B_j(\rho)\ne0\}.
\]
This exists since $Q(\rho)\ne0$. For all sufficiently large integers $n$, Theorem~\ref{allspec} below gives
\[
 z^{-u}H(z,z^n)=S_{H,n}(z)C_{H,n\bmod L_H}(z),
\]
where $S_{H,n}$ is a single minimal Salem polynomial and the $C_{H,b}$ are fixed cyclotomic products. The Salem roots approach $\rho$ from below precisely when $B_k(\rho)>0$.

\begin{theorem}[Finite representation]\label{cover}
Fix a positive integer $s$ and choose $w=\kappa$ or $w=\ell$. The set of minimal Salem polynomials with $1<\alpha<\rho$ and $w(S)\le s$ is the union of a finite exceptional set and finitely many sets
\[
 \{S_{H,n}:n\ge n_H\}
\]
with $H$ eligible and $B_{k(H)}(\rho)>0$. Every member of each displayed tail satisfies the prescribed bound.
\end{theorem}

In particular the exponent runs through every integer from $n_H$ onwards. Families may overlap, and the proof does not compute the list or its thresholds. An arbitrary family satisfying Theorem~\ref{main} is contained, up to finitely many members, in such a union. It may omit infinitely many members of every tail.

Corollary~\ref{slopes} gives the slope $r/k$ on each tail. For a classical family $H=PY-Q$ it is one. In general the difference $D-(r/k)N(\alpha)$ is a periodic function of $n$ up to $o(1)$. Moreover $\kappa(S_{H,n})$ and $\ell(S_{H,n})$ are themselves eventually periodic by Corollary~\ref{minperiod}. The proof compares intersections of families. Periodicity of the particular correction $C_{H,n\bmod L_H}$ alone would not control the minima over all multipliers.

\subsection{An example}
\begin{example}\label{ex}
For Lehmer's polynomial
\[
 S=z^{10}+z^9-z^7-z^6-z^5-z^4-z^3+z+1
\]
we have $(z-1)S=z^8P-Q$ and
\[
 g=x^5+x^4-5x^3-5x^2+4x+3,\qquad
 h=(x-2)(x+1)(x^2+x-1).
\]
The signs of $g$ at $-2$, the four roots of $h$ in increasing order, and $207/100$ are $-,+,-,+,-,+$. Indeed $g\equiv x+2\bmod (x^2+x-1)$. Thus the roots of $g$ have the required locations, with $\beta<2.07<\rho+1/\rho$. Reduction modulo two gives the irreducible quintic $x^5+x^4+x^3+x^2+1$ (it has no linear or irreducible quadratic divisor). The quadratic $z^2-\beta z+1$ is irreducible over $\Q(\beta)$ since its discriminant is negative at a real embedding. This verifies minimality. The five residues are positive and sum to one, so $\tau(g)=1$, and $(z-1)S$ has six terms. We use this last multiple to illustrate the proof. McKee and Smyth \cite[Introduction]{short} give the shorter multiple
\[
 (z^2-z+1)S=z^{12}-z^7-z^6-z^5+1.
\]
Thus $\kappa(S)\le5$, and their result gives $\ell(S)=5$.
\end{example}

\begin{figure}[htbp]
\centering\includegraphics[width=.98\linewidth]{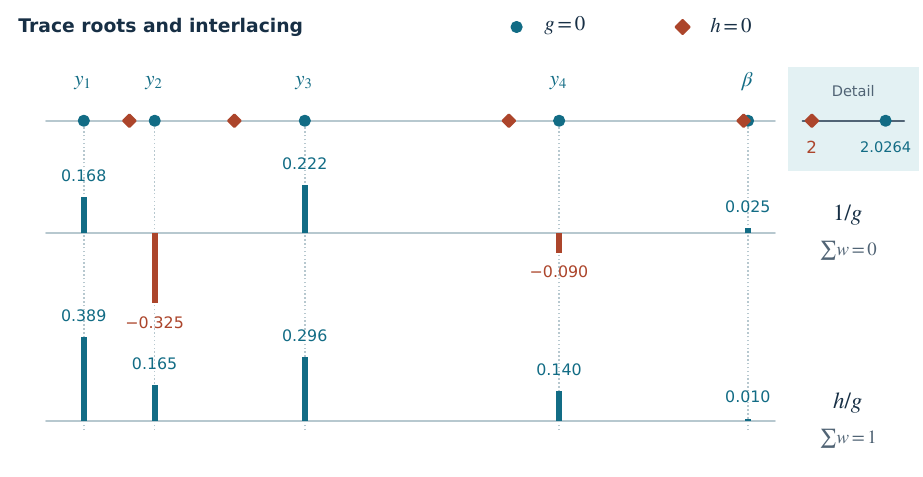}
\caption{Lehmer's trace polynomial in Example~\ref{ex}. Circles mark the roots of $g$ and diamonds the roots of $h$. The inset separates $2$ from $\beta$. Both residue plots use the same vertical scale. Labels are rounded independently.}\label{fig:lehmer}
\end{figure}
Figure~\ref{fig:lehmer} also shows why the minima can differ. For the numerator $1$ the signed sum is zero and $M_g(1)\approx0.830$. To certify $\sigma(g)<1=\tau(g)$, isolate the roots in intervals of radius $10^{-5}$ about
\[
 -1.88661,\quad -1.46888,\quad -0.58466,\quad 0.91373,\quad 2.02642
\]
by opposite endpoint signs. On $[-2,2.1]$, $|g''|<320$. Evaluating $|g'|$ at the centers and subtracting $0.0032$ gives upper bounds $0.17,0.33,0.23,0.10,0.03$ for the five absolute residues after taking reciprocals. Their sum is below one.

\subsection{Relation to earlier results}
T.~A. Salem \cite[Theorems 7 and 10]{TAS} proves that at fixed tameness bound there is a gap above one and every limit point is Pisot. These conclusions already apply to signed witnesses with arbitrary auxiliary degree, by the passage to moments in Section~2. We give an alternative proof of the accumulation step in Proposition~\ref{acc}, using Cantor's theorem and shifts of the origin as in \cite{TAS}. Our question concerns the structure of the family near the remaining possible limit $\rho$. We obtain a degree estimate there and recover integral polynomials of bounded length.

Salem also treats absolute partial-fraction bounds with cyclotomic factors \cite[Corollary 9 and Remarks 29 and 34]{TAS}. Our interpolation formula gives a direct sufficient condition for tameness in this setting. The last interval in his trace formulation of interlacing \cite[Remark 30]{TAS} differs from ours. With no auxiliary nodes, let $\gamma$ be the largest root of $g$ in $(-2,2)$. His last interval is $(\gamma,2)$ and ours is $(\gamma,\beta)$. The zero at $2$ in Example~\ref{ex} distinguishes the admissible witnesses. This observation alone does not distinguish the optimized indices.

Huang \cite[Theorems 1 and 2]{Huang} relates the mass of a positive measure with integral power moments to its support size and the degree of its exterior node. In our notation, for positive residues of total mass $W$ and $\log\alpha\le1/4$, his inequality (3) reads
\[
 d\log(1/(2\log\alpha))<\deg(gc)\big(\log(8W)+2\big).
\]
The power moments are integral by the remainder formula in Section~2. More generally, along any such sequence with $t=\log\alpha\to0$, Huang's Theorem~14 gives
\[
 \liminf\frac{t^{1/3}}{\log(1/t)}
 \frac{\deg(gc)}{d}\log(2W)\ge\frac{2^{1/3}}{3}.
\]
This quantifies the growth required of the support or mass, including when the mass varies. At bounded mass, the tame gap already excludes approach to one with unrestricted auxiliary degree. Here we recover a positive interlacer on $g$ and study the rate of approach to $\rho$.

For $\tau_*=1$, the preprint of Chen \cite[Theorem C]{mirror} reports that the only possible number in $(1,20/17]$ is Lehmer's, allowing arbitrary finite supplements, and classifies the 22 pairs of supplements and interlacers at Lehmer's number, including ten with empty supplement. Dividing an interlacer of larger mass by its leading coefficient can destroy integrality.

McKee and Smyth \cite[Theorem 7.3]{MS} obtain every Salem number by solving an equation involving an interlacing quotient. In their construction the polynomials in the quotient can vary with the representation. Our positive conclusion prescribes the denominator $g$ in the trace variable and bounds the leading coefficient of its interlacer across a family. See also \cite[Section 6 and Proposition 9.1]{MS} for Pisot representations and a restriction below $\rho$ in the case $\varepsilon=1$ of their equation (7.1).

The arithmetic interpretation of the residues is especially simple for $c=1$. Let $K_\beta=\Q(\beta)$, $\mathcal A=\Z[\beta]$, and write
\[
 \mathcal A^\vee=\{u\in K_\beta:\operatorname{Tr}_{K_\beta/\Q}(u\mathcal A)
 \subseteq\Z\}
\]
for the trace dual of the order. Here the field trace sums all embeddings, whereas the trace variable $z+z^{-1}$ pairs reciprocal roots. The embeddings of $u=h(\beta)/g'(\beta)$ have values precisely $w_y$. The identity $\mathcal A^\vee=g'(\beta)^{-1}\mathcal A$ gives the usual correspondence between monic integral interlacers and totally positive elements of trace one \cite[Proposition 12 in the preprint]{Y}. Here totally positive means positive under every real embedding. For general positive leading coefficient the same correspondence gives $\tau$ as the least trace of such an element, while $\sigma$ minimizes the sum of absolute embedding values over nonzero elements of the trace dual. The order need not be maximal. We use interpolation directly, which also treats the reducible denominator $gc$.

For a Laurent polynomial $F$ in $k$ variables, write
\[
 m(F)=\int_{\T^k}\log|F|\,dm,\qquad M(F)=\exp m(F)
\]
for its logarithmic Mahler measure and its Mahler measure, respectively. Here $\T$ is the unit circle and $dm$ denotes probability Haar measure. By Jensen's formula $m(SC)=\log\alpha$. Dobrowolski and Smyth \cite[Theorems 1 and 2]{DS} bound coefficient height in terms of the number of terms and Mahler measure, and show that zero is isolated among logarithmic measures of integral polynomials with a bounded number of terms. Thus a gap above one at fixed $\kappa$ already follows from earlier work. Smyth \cite[Theorem 3]{closed} gives the corresponding isolation at bounded length. A recent preprint of Chen \cite[Theorem 1]{Chen} gives the explicit inequality $\log\alpha>2^{-18}\kappa(S)^{-3}$ by applying its sparsity bound to a minimizing product.

McKee and Smyth \cite[Theorems 1 and 2]{short} classify the shortness-five case and give twelve infinite families at shortness six with finitely many exceptions. Their explicit list of sporadic examples is restricted to $\alpha\ge1.01$. For a fixed irreducible nonreciprocal Pisot polynomial $P_0$, their Theorem~3(i) credits Chinburg's Lemma~2.2 for the finiteness of the cyclotomic orders in $z^nP_0\pm P_0^*$. Here $P_0^*$ denotes the reversal. The bounds on cyclotomic factors in \cite[Proposition 2.5]{short} already lead to a common multiplier within a classical fixed family. Theorem~\ref{cover} treats every fixed support or length bound below $\rho$ but does not give an explicit enumeration. We obtain a common multiplier for the entire bounded class.

For clarity, bounded shortness and bounded support are already equivalent here. Choose a product $F=SC$ attaining $k=\kappa(S)$. It has nonzero constant term and $k\ge2$. By \cite[Theorem 1]{DS},
\begin{equation}\label{length}
 \kappa(S)\le\ell(S)\le\|F\|_1\le k\,2^{k-2}M(F)<k\,2^{k-2}\rho .
\end{equation}
The first inequality uses integrality. For a sharper estimate, Akhtari and Vaaler \cite[Theorem 1.1]{AV} bound the coefficient in position $j$ in increasing exponent order, starting at zero, by $\binom{k-1}{j}M(F)$ in absolute value. Thus $\ell(S)\le 2^{k-1}\alpha$. Either estimate permits a separate multiplier for each $S$. The convergence of logarithmic Mahler measures in Section~\ref{sparse} is an instance of the Boyd--Lawton specialization theorem \cite[Theorem 2]{Lawton}. We give a direct proof.

\subsection{Strategy and uniformity}
The immediate inequalities are
\[
 \sigma_*\le\sigma\le\tau,\qquad \sigma_*\le\tau_*\le\tau .
\]
Interpolation and a Poisson measure turn a bounded signed witness into a tame sequence. The main forward implication goes from tameness to bounded $\kappa$. Applying $P$ in the forward shift delays growth by about $N$ indices. Moving the origin then supplies enough negative indices for local differences. The surviving positions need not be commensurable on the scale $N$. We retain their additive relations and use selected Hankel determinants to obtain a finite denominator. The same denominator produces arbitrarily accurate approximations. A lower bound for the growing amplitude of an integral sequence forces exact divisibility, and a winding number counts the interior zeros.

Conversely, bounded $\kappa$ gives bounded $\tau$. Section~\ref{sparse} separates fixed and diverging exponent differences in a sparse product. A rigidity argument leaves one moving exponent in the irreducible factor containing the Salem roots. Section~\ref{special} counts all the circle roots for every sufficiently large exponent. In Section~\ref{families} we return to the full product to preserve the given bound, then obtain a finite cover. A partial logarithmic derivative of the irreducible factor gives positive residues on $g$ in Section~\ref{positive}. The periodic cyclotomic corrections give the common multiplier in Section~\ref{uniform}.

The order of choices is important. In the forward argument we first fix a cost bound and extract one subsequence for all fixed convolution orders. Only then do we choose the size of a Hankel matrix. The resulting finite denominator is fixed before testing it at different accuracies. In the converse, we first fix $H$ on a subsequence. Bounds on torsion orders and phase derivatives may depend on $H$. Passing to a finite cover makes these bounds uniform in the Salem degree.

The family $Q-z^nP$ from Example~\ref{ex} will illustrate the forward argument in Sections~\ref{expand}--\ref{forward}. Two moving shifts in a numerator will give a singular limiting measure and an infinite-rank Hankel matrix. A finite relation will nevertheless recover the denominator. The example starts from a sequence indexed by all integers and uses only its nonnegative indices as input.

In estimates $A\ll B$ means $|A|\le C B$, $A\gg B$ means $B\ll A$ for nonnegative quantities, and $A\asymp B$ means both bounds. Subscripts indicate fixed parameters on which constants may depend. After extraction a constant may depend on the chosen subsequence, but is independent of its running index.

\section{Integral moments and accumulation}
All compact groups below carry probability Haar measure unless another measure is specified. We use Borel measures. An atom here is a point with nonzero mass.

\begin{definition}
A bilateral integral sequence for $\alpha$ has the form
\begin{equation}\label{row}
 b_j=v\alpha^j+e\alpha^{-j}+\widehat\mu(j)\in\Z
 \qquad(j\in\Z),
\end{equation}
where $v,e$ are real and $v\ne0$. Its representation has cost $|v|+|e|+\|\mu\|$.
\end{definition}

For the scaled Chebyshev polynomials $C_j(x)=2T_j(x/2)$ take $C_0=2$, $C_1=x$, $C_{j+1}=xC_j-C_{j-1}$ for $j\ge1$. Then $C_j(z+z^{-1})=z^j+z^{-j}$. By polynomial division and Lagrange interpolation,
\[
 b_j=\sum_{G(y)=0}w_y C_{|j|}(y)
 =[x^{n-1}](hC_{|j|}\bmod G)\in\Z .
\]
Here the remainder has degree less than $\deg G$. The lifts of $y$ solve $z+z^{-1}=y$. Put mass $w_y$ on each of the two inverse lifts of every $y\ne\beta$, counting a coincident endpoint twice. This gives \eqref{row} with $v=e=w_\beta$ and cost at most $2M_G(h)$.

A representation \eqref{row} of cost at most $B$ gives \eqref{tame} with the same bound. Indeed the Poisson probability $\pi_r$ with density $(1-r^2)/|z-r|^2$ relative to circle Haar has moments $r^{|j|}$ for $0<r<1$. On $j\ge0$ take $A=v$ and replace $\mu$ by $\mu+e\pi_{1/\alpha}$. The restriction to nonnegative indices matters because the Poisson moments are even in $j$. For the comparison with positive power moments above, replace $C_{|j|}$ in the remainder formula by $x^j$ for $j\ge0$.

\begin{prop}\label{acc}
If distinct real numbers $\alpha_i>1$ converge to a finite $b$ and admit representations \eqref{row} of bounded cost even just for $j\ge0$, then $b$ is Pisot.
\end{prop}
\begin{proof}
Let $u_j=A b^j+\int z^j\,d\nu(z)$ be integral for every $j\ge0$, $b\ge1$, $A\ne0$, with $\nu$ a finite complex measure on the circle. Near zero its series agrees with
\[
 F(s)=\frac{A}{1-bs}+\int\frac{d\nu(z)}{1-sz}.
\]
The right side continues meromorphically throughout the open disk. A meromorphic function has \emph{bounded characteristic} in the disk if it is a quotient of two bounded holomorphic functions there. For a positive measure the transform with kernel $(1+sz)/(1-sz)$ has nonnegative real part, hence is a quotient of bounded analytic functions by the Cayley transform. Adding the mass and dividing by two gives the displayed integral. Decomposition into four positive measures, addition and the rational term preserve bounded characteristic. Cantor \cite[Theorem 1]{Cantor} gives rationality. This is a theorem about the limit series. There is no demand for a uniform recurrence order over the original rows.

Rationality gives a constant-coefficient recurrence beyond a finite prefix, so the span of the shifts $(u_{j+k})_{j\ge0}$, $k\ge0$, has finite dimension. This dimension is the same over $\C$ and $\Q$ since the entries are integers and rank is detected by finite minors. Choose finitely many coordinates separating that rational span. Its integral sequences embed into a finite power of the integers and span the space since they contain the original shifts. They form a full lattice stable under forward shift. The shift's monic integral characteristic polynomial yields a recurrence, so $F\in\mathbb Q(s)$ and the inverses of all poles (the reciprocal poles) are algebraic integers. Reducing over the rationals ensures every conjugate of a nonzero reciprocal pole occurs.

For $b>1$ there is exactly one pole in the open disk, at $1/b$. For $|\zeta|=1$,
\[
 \lim_{r\uparrow1}(1-r)\left(F(r/\zeta)-\frac{A}{1-br/\zeta}\right)=\nu(\{\zeta\}),
\]
by domination by 1 of the normalized integral kernel. This uses the continuation, never the Taylor series beyond its convergence radius. A circle pole for $b>1$ must therefore be simple and requires a nonzero atom at its reciprocal. For $b=1$, the finite limit $(1-r)F(r)$ at one is rational by cancellation over $\mathbb Q$, and equals $A+\nu(\{1\})$.

Return to the sequence in the proposition. Change the signs of the representations as necessary so that $v_i>0$. Forward shifts preserve integrality. Multiplication of a measure by $z^N$ preserves its variation even for unbounded $N$. Closed norm balls of measures on the circle are weak-star sequentially compact by separability of continuous functions. Each extraction is simultaneous for all fixed moments. A convergent sequence of integers has integral limit.

\emph{First crossing for $b>1$.} Choose the least nonnegative $j_i$ with $v_i\alpha_i^{j_i}\ge1$. The amplitude $v_i\alpha_i^{j_i}$ is at most $\max(\sup v_i,\sup\alpha_i)$. Extract limits of the normalized growing and reflected amplitudes and of $z^{j_i}\mu_i$. The growing limit is at least 1. A remaining term $e'b^{-j}$ is represented by $e'$ times circle Poisson probability at $1/b$, as follows from the geometric series for its Fourier expansion. When $v_i\to0$ the reflected term already vanishes. By the rationality argument above, $b$ is an algebraic integer and every other conjugate has modulus at most 1.

\emph{Second crossing for $b>1$.} Fix the minimal polynomial $R$ of this particular limit. Apply $R(E)$ with $E$ the forward shift to the original rows. The new growing coefficient $u_i=v_i R(\alpha_i)$ tends to zero and is eventually nonzero by distinctness. The reflected coefficient $e_iR(\alpha_i^{-1})$ is bounded. Take the first nonnegative $K_i$ with $|u_i|\alpha_i^{K_i}\ge1$. Then $K_i\to\infty$, the reflected contribution tends to zero and the signed growing coefficient has a subsequential nonzero limit. Take a weak-star limit $\sigma$ of $z^{K_i}\mu_i$. The filtered limit measure is exactly $R(z)\sigma$ by continuity of multiplication by a fixed continuous function. It has no atom at any circle zero of $R$. A circle conjugate of $b$ would be a reciprocal pole by the rationality argument above, requiring just such an atom. Thus $b$ is Pisot.

The order of limits matters here. Individual measures without an atom at a point can converge to a point mass there. The fixed factor $R$ survives passage to the limit and gives $|R\sigma|(U)\le\sup_U|R|\,\|\sigma\|$ in each neighborhood $U$ of a zero.

\emph{The endpoint $b=1$.} Apply $E-1$ to the original rows and shift to the first crossing of $\sqrt2$ by $v_i(\alpha_i-1)\alpha_i^{K_i}$. Eventually the value belongs to $[\sqrt2,\sqrt2\alpha_i)$, so its limit is $\sqrt2$. The reflected amplitude tends to zero by its factor $\alpha_i^{-1}-1$, even without any rate for $K_i\log\alpha_i$. The limit measure is $(z-1)\sigma$ and has no atom at 1. The rationality of the limit at one forces $\sqrt2$ to be rational. This contradiction excludes 1 independently of any quantitative gap bound.
\end{proof}
Consequently a fixed cost bound implies finiteness below $\rho-\epsilon$, by compactness and Siegel's theorem. Neither a lower bound on $|v|$ nor a bound on the number of atoms has entered the argument.

\section{Two local results for integral moments}\label{local}
For a Laurent polynomial $L$, write $(L*b)_j=\sum_l L_l b_{j-l}$. This convolution multiplies the two exponential terms of \eqref{row} by $L(1/\alpha)$ and $L(\alpha)$, and the measure by $L(1/z)$. We call $L$ a filter. We first treat intervals on which the exponential terms are small.

\subsection{Local differences}
A character is a continuous homomorphism to $\T$, and a trigonometric polynomial is a finite complex linear combination of characters. For a discrete abelian group $A$, its compact dual $\widehat A$ consists of homomorphisms $A\to\T$ with the topology of pointwise convergence. A Fourier--Stieltjes function on $A$ is the transform of a finite complex measure on $\widehat A$. The coset ring is the collection generated by cosets of subgroups under finite Boolean operations.

\begin{lemma}\label{filter}
Let $T_i\to\infty$, let $I$ be a compact interval inside an open interval $J$, and let $b_i(j)$ be integers. Suppose $b_i(j)=\widehat\mu_i(j)+o(1)$ uniformly on each compact subinterval of $J$ in the coordinate $j/T_i$, with $\sup_i\|\mu_i\|<\infty$. On a subsequence there is a fixed $k$ and a product $L_i=\prod_{u=1}^k(1-z^{d_{u,i}})$ with positive integer shifts $d_{u,i}=o(T_i)$ for which $L_i*b_i$ has bounded absolute coefficient sum on $T_iI$.

More precisely, there are finitely many open intervals $I_t$ centered at points $t\in I$ covering $I$ and integral sequences $B_{t,i}$ with bounded absolute sums, supported within $o(T_i)$ of $tT_i$, such that
\[
 (L_i*b_i)_j=(L_i*B_{t,i})_j\qquad (j/T_i\in I_t).
\]
\end{lemma}
\begin{proof}
Fix a nonprincipal ultrafilter on the positive integers. It contains every cofinite set, excludes the empty set, is closed upward and under finite intersections, and selects exactly one of each complementary pair. A property holds on a large set if its index set belongs to that ultrafilter. An ultralimit is a value whose every neighborhood contains the terms on a large set. Bounded scalar sequences have unique limits along the ultrafilter, and finitely many large sets have large intersection. At $t\in I$ put $j_i=\lfloor tT_i\rfloor$. Form the ordered group $A$ of integer sequences $u_i$ with $u_i/T_i\to0$ along the ultrafilter, identifying sequences equal on a large set and ordering them by comparison on a large set.

The limit $b(u)=\lim b_i(j_i+u_i)$ has finite integer range. It is Fourier--Stieltjes. Indeed, on any finite list of shifts the integer relations form a finitely generated module, so they hold simultaneously on a large set. Evaluation at a circle point on those indices defines a character on the subgroup generated by the list, extending to $A$ by the extension property of divisible abelian groups. Divisibility here means that every element has a $k$th root for every $k\ge1$. The bound on $\|z^{j_i}\mu_i\|$ therefore gives a bounded functional in the supremum norm on trigonometric polynomials on $\widehat A$. Density and the representation theorem for measures give the assertion.

Fourier--Stieltjes functions form an algebra by convolution. Interpolating on the finite range shows that the indicator of each level is Fourier--Stieltjes. Each indicator is the transform of an idempotent measure on the compact dual, by Fourier uniqueness applied to its convolution square. Cohen's idempotent theorem \cite[Theorem 1.1]{GS} puts each level in the coset ring. Inclusion--exclusion writes $b$ as an integral linear combination of coset indicators. For every nonsingleton coset take a positive element of its subgroup. The product of differences with these shifts kills all such terms. What remains is the same product applied to the finite sum of singleton terms, namely the point indicators with their coefficients before differencing.

Choose representatives of the shifts and singletons, translating the latter by $j_i$ to form $B_{t,i}$. This equality holds throughout some interval $|j-j_i|<\delta T_i$ with fixed $\delta>0$ on a large set. Otherwise a nearest discrepancy would give a shift $o(T_i)$ along the ultrafilter, contradicting equality of the integer limits. Cover $I$ by finitely many intervals of half these radii and multiply the corresponding products. The extra shifts total $o(T_i)$ and hence preserve each equality on the smaller interval. Taking ordinary subsequences with all relative shifts tending to zero proves the claim. For countably many applications we use the same ultrafilter and choose strictly increasing indices, the $i$th satisfying the first $i$ finite requirements with relative errors at most $1/i$.
\end{proof}

\subsection{A zero interval before the origin}
We call a known interval of zero entries padding. When a sufficiently long initial interval vanishes we can dispense with the differences, even with an error near the right endpoint.

\begin{lemma}\label{pad}

Let $m_i,H_i$ be nonnegative integers. Suppose integer rows $b_i(j)$ vanish for $-m_i\le j<0$, and on $[-m_i,H_i]$ they differ from moments of complex circle measures of uniformly bounded variation by at most
\[
C e^{-c(H_i-j)}+o(1)
\]
with uniform $o(1)$, fixed $c>0$ and $m_i\ge c' H_i$ for fixed $c'>0$. Then the number of nonzero entries on $[0,H_i]$ is uniformly bounded. This also bounds their absolute sum since their heights are bounded.

\end{lemma}
\begin{proof}

If the counts are unbounded, pass to a subsequence on which they tend to infinity. Write $d_1>d_2>\cdots$ for the decreasing list of distances $H_i-j$ at nonzero entries, suppressing the row index. Every fixed $d_r$ tends to infinity. Use a nonprincipal ultrafilter for all limits below. Call a fixed index $r$ a break if $\lim (d_r-d_{r+1})/d_r>0$.

There must be infinitely many breaks. Otherwise from some fixed $r$ onward all $d_s/d_r\to1$ for fixed $s\ge r$. Center at $j_r=H_i-d_r$ and take the discrete ordered group $\Gamma$ of integer sequences with $v_i/d_r$ tending to zero along this ultrafilter, modulo ultrafilter equality. The function
\[
b(v)=\lim b_i(j_r+v_i)
\]
is well defined with finite integer range. Padding on the left and $d_r\to\infty$ make the approximation error vanish. It is a Fourier--Stieltjes function on $\Gamma$. Indeed for any finite list of shifts the integer relations among them are finitely generated and hold simultaneously on an ultrafilter-large set of rows. Each circle point therefore defines a character on the subgroup generated by the list on those rows, extending to $\Gamma$ by divisibility of the circle. The row variation bound gives the bounded functional on trigonometric polynomials on the compact dual, hence a representing measure.

By polynomial interpolation on the finite range and the Cohen idempotent theorem \cite{GS}, its support belongs to the coset ring. Only finitely many points of a coset-ring set in an ordered abelian group can have finitely many predecessors in the set. To see this, decompose into finitely many Boolean atoms, each a coset minus finitely many cosets. At a surviving point $x$ of an atom with nontrivial underlying subgroup, take a positive element $v$ of that subgroup. On $x+\mathbb Z v$ each exclusion misses index zero and removes at most a singleton or a residue class. Negative multiples of a common period avoid all periodic exclusions and give infinitely many points below $x$ after deleting finitely many singletons. Thus only the singleton atoms can contribute points with finitely many predecessors. But each of the infinitely many distinct shifts $j_s-j_r$, $s\ge r$, has at most $s-1$ support points below it by the corresponding row bound. Indeed, any $s$ distinct predecessors in the limit would coexist in one row by finite intersection. This is a contradiction.

Select arbitrarily many breaks $r_1<\cdots<r_K$ so that, writing $D_j'=d_{r_j}$ and $g_j=d_{r_j}-d_{r_j+1}$,
\[
D_{j+1}'-D_K'<g_j \qquad (1\le j<K) \tag{E}
\]
on an ultrafilter-large set of rows. Indeed after choosing $r_j$, put $x_s=\lim d_s/d_{r_j}$ for $s\ge r_j$ and $x_*=\inf_{s\ge r_j}x_s$. Choose the next break with $x_{r_{j+1}}-x_*<(1-x_{r_j+1})/2$. The right side is positive and the rule guarantees (E) for any subsequent final choice.

Fix a row, write its entries as $b(j)$ and its endpoint as $H$, and test its measure, after pushing $z^H\,d\mu(z)$ forward under $z\mapsto z^{-1}$ so the moment at $d$ approximates $b(H-d)$, against the upper-right entry of the ordered product
\[
\prod_{i=1}^K(1+q^2)^{-1/2}
\begin{pmatrix}1&q\epsilon_i z^{D_i'}\\-q\epsilon_i z^{-D_i'}&1\end{pmatrix},
\quad q=K^{-1/2},\quad \epsilon_i=\operatorname{sgn}b(H-D_i').
\]
Each matrix is unitary on the circle. The linear terms have aligned signs. Every higher odd term has frequency $D_i'-D_j'+D_k'-\cdots+D_l'$ with strictly increasing indices. The amount subtracted from $D_i'$ is positive and at most $D_{i+1}'-D_K'$, by disjoint intervals. By (E) the frequency lies strictly between consecutive support distances $d_{r_i+1}$ and $d_{r_i}$. The row entry there is zero and the distance tends to infinity. For fixed $K$ all approximation errors vanish. The integral thus has limiting magnitude at least $(1+1/K)^{-K/2}\sqrt K$, contradicting the variation cap for large $K$. Only after passage to the limit at fixed $K$ do we increase $K$.
\end{proof}

\subsection*{Why the length of the zero interval matters}
Give equal mass to the $q$th roots of unity, with total mass one. The moments $b(j)=\mathbf1_{q\mid j}$ vanish for $-(q-1)\le j<0$, yet $[0,q^2]$ contains $q+1$ nonzero entries. Thus diverging left padding alone cannot replace the proportional zero interval in Lemma~\ref{pad}. The difference $1-z^q$ kills the row exactly. No nonzero polynomial of degree less than $q$ does so, since its shifts occupy distinct residue classes. This illustrates why Lemma~\ref{filter} controls support size while allowing the shifts to grow.

\section{Two sequences and a common expansion}\label{expand}
In Sections \ref{expand}--\ref{forward} let $1<\alpha_i\to\rho$ from below, $t_i=\log\alpha_i$, $a_0=1/\rho$, $\gamma=\log\rho$ and $N_i=N(\alpha_i)$. Suppressing indices where convenient, we have
\[
 |Q(1/\alpha)|=\alpha^{-N-3},\qquad
 |1/\alpha-a_0|=\exp(-\gamma N+o(N)).
\]
The first identity explains the scale $N$. Each application of $Q$ delays growth by approximately $N$ indices. We will prove the following two results together up to the point where their measure hypotheses differ.

\begin{theorem}\label{bil}
For each $B$ there exist $K_B,\eta_B>0$ such that if a Salem number $\rho-\eta_B<\alpha<\rho$ is $B$-tame, there is a cyclotomic product $C$ with
\[
 \|SC\|_1\le K_B,\qquad \deg(SC)\le K_B N(\alpha).
\]
\end{theorem}

\begin{prop}[Obstruction for a padded sequence]\label{one}
There is no sequence of integral power series $R_i=\sum_{j\ge0} r_{i,j}z^j$, real numbers $0<c_*\le |c_i|\le c^*$ and complex circle measures $\xi_i$ of uniformly bounded variation satisfying the following three conditions. Set $r_{i,j}=0$ for $j<0$ and write $[F]_{<k}$ for truncation to indices below $k$.
\begin{align}
 r_{i,j}&=c_i\alpha_i^j+O(1) &&(j\ge0),\tag{A}\label{os1}\\
 \|[Q^mR_i]_{<\lfloor mN_i\rfloor}\|_1&=O_m(1) &&(m\in\Z,\ m\ge1),\tag{B}\label{os2}\\
 \widehat\xi_i(l)&=c_i\alpha_i^l-r_{i,l}+o(1) &&(|l|\le M N_i).\tag{C}\label{os3}
\end{align}
The last estimate is uniform for each fixed $M>0$.
\end{prop}

The proposition requires no algebraicity. For Theorem \ref{bil} we start with any sequence of $B$-tame inputs approaching $\rho$ from below and seek the stated bounds on a subsequence, with a constant allowed to depend on that subsequence. The uniform assertion follows by contradiction. We first construct the expansion separately for each problem. Sections~\ref{relation} and~\ref{red} use the common properties of these expansions. Section~\ref{onesec} then proves Proposition~\ref{one} and deduces a lower bound for a nonzero amplitude. Section~\ref{forward} uses that bound to complete Theorem~\ref{bil}.

The lower bound on $|c_i|$ in Proposition~\ref{one} matters. If it is omitted, take $c_i=e^{-N_i^2}$, $r_{i,j}=\lfloor c_i\alpha_i^j\rfloor$ for $j\ge0$ and $\xi_i=0$. Every fixed scaled window eventually sees only zeros in the row and a uniformly negligible exponential, while the global rounding error is less than one.

\subsection{Lists of exponents}
A row is one sequence of integers at a fixed $i$. We distinguish the \emph{tame case} of Theorem~\ref{bil} from the \emph{padded case}, in which we assume the data of Proposition~\ref{one} for a contradiction. The negative indices in the tame case are obtained by a shift and can have nonzero values. In the padded case they are zero by definition.

In the tame case start with \eqref{tame} and set
\[
 s_i=\max(0,\lfloor-\log|A_i|/t_i\rfloor),\qquad
 k_i=s_i+\lfloor N_i\rfloor .
\]
Use the forward shift $E$ before recentering. For $j\ge-k_i$ put
\begin{align*}
 b'_{i,j}&=(P(E)b_i)_{j+k_i}
 =b_{i,j+k_i+3}-b_{i,j+k_i+1}-b_{i,j+k_i}\\
 &=c_i\alpha_i^j+\widehat\eta_i(j),\\
 c_i&=A_i\alpha_i^{k_i}P(\alpha_i),\qquad
 d\eta_i(z)=z^{k_i}P(z)\,d\mu_i(z).
\end{align*}
Every input index is nonnegative. Since $\alpha_i^{-1}<|A_i|\alpha_i^{s_i}\le\max(1,B)$ and $P(\alpha_i)=-\alpha_i^{-N_i}$, we have
\[
 \rho^{-2}<|c_i|\le\max(1,B),\qquad
 \|\eta_i\|\le3B,\qquad k_i\ge N_i-1 .
\]
No upper bound on $s_i$ is needed. For fixed $m\ge1$ and $j\ge-k_i+3m$ the row $Q^m*b'_i$ differs from the moments of $Q(1/z)^m\eta_i$ by at most
$\max(1,B)\alpha_i^{j-m(N_i+3)}$. This tends uniformly to zero on each compact scaled subinterval of $(-1,m)$, and the measure has variation at most $3^{m+1}B$. Use the closed window $[-1/2,m-1/4]$ at scale $N_i$. Outside the available domain we may temporarily complete the row by arbitrary integers.

Apply Lemma \ref{filter} to this window, for each fixed positive integer $m$, retaining the singleton lists, the shifts, and the actual nonzero terms of $L_{m,i}*Q^m*b'_i$ in the window. Choose a common subsequence as in that lemma.

For each fixed $m$, write the resulting filter as $L_{m,i}=\prod_{r=1}^{k_m}(1-z^{d_{ri}})$ with positive integer $d_{ri}=o(N_i)$. In particular
\[
\|L_{m,i}\|_1\le 2^{k_m},\quad
L_{m,i}(1/\alpha_i)\ge (1-1/\alpha_i)^{k_m}\ge l_m>0
\]
eventually. These constants need not work for any other $m$.

The least original index needed on the closed window is at least
\[
 k_i+\lceil-N_i/2\rceil-3m-\deg L_{m,i}
 \ge N_i/2-1-3m-\deg L_{m,i}\longrightarrow\infty .
\]
Thus the temporary completion affects none of the retained identities. This estimate is for each fixed $m$.

In the padded case take $L_{m,i}=1$ and retain the finite lists from \eqref{os2}. In both cases the number and integer coefficients of the terms of each list can be fixed by extraction. Retain also the constant sequence $1$ and $\lfloor N_i\rfloor$. After diagonal extraction all recorded positions divided by $N_i$ converge and every integer combination of positions is eventually constant or tends to a signed infinity.

\subsection{The group of positions}
Let $\mathcal G$ denote the countable group generated by these sequences modulo eventual equality. Put
\[
 w(u)=\lim_i u_i/N_i,\quad {\mathcal G}_0=\ker w,\quad \Gamma=w({\mathcal G})\subset\R,\quad
 K=\widehat{\mathcal G},\quad K_0=\widehat{{\mathcal G}_0},\quad {H_0}=\widehat\Gamma\subset K.
\]
We call $w(u)$ the weight of a position. We have $1\in\Gamma$ from $\lfloor N_i\rfloor$, whereas the constant sequence $1$ has weight zero. Write $X^u$ for the character corresponding to $u$ and $X$ for the character of the constant sequence $1$. A group polynomial in $\Z[{\mathcal G}]$ is a finite integral sum of these characters. Its specialization at index $i$ replaces $X^u$ by $z^{u_i}$. Every fixed finite identity specializes correctly eventually, by the choice of subsequence. We do not specialize infinite sums.

A group polynomial is homogeneous of weight $p$ if every term has that weight. A homogeneous fraction of weight $p$ is a monomial of weight $p$ times a fraction over $\Z[{\mathcal G}_0]$. The elements of weight zero can still have unbounded representatives. For example, $\lfloor\sqrt{N_i}\rfloor$, if recorded, gives a variable distinct from every power of $X$. Each finitely generated subgroup of $\mathcal G$ containing $1$ is free abelian with $1$ primitive, hence its ring is a Laurent polynomial ring with $X$ among the variables. The irreducible cubic $Q(X)$ is prime there. Divisibility by $Q^j$ is unchanged on enlarging this subgroup, by separating cosets. Thus order at $Q$ is well defined on the fraction field of $\Z[{\mathcal G}]$. We call a fraction regular at $Q$ if its order is nonnegative, and denote the ring of such fractions by $\mathcal O$.

Here a primitive element is one that belongs to a lattice basis. Multiplication in the group ring is given by $X^u X^v=X^{u+v}$. We identify $Q$ with $Q(X)$ and set $\operatorname{ord}_Q(A/B)=v_Q(A)-v_Q(B)$ for nonzero fractions, where $v_Q$ counts factors of $Q$ in a common finite lattice. A pole of order $b$ has order $-b$.

\run{Two moving scales}\label{run:start}
Put $\delta=\sqrt2-1$, $s=\lfloor\sqrt n\rfloor$, $t=\lfloor\delta n\rfloor$, and consider
\[
 W_n=Q-z^nP,\qquad B_n(z)=\frac{4(1+z^s+z^t)}{W_n(z)}.
\]
All assertions about this sequence concern sufficiently large $n$. The function $Q/P$ on the circle has winding number $1-2=-1$ by the argument principle. Winding about zero is the net change of a continuous argument divided by $2\pi$. Write $(Q/P)(e^{iu})=e^{i\phi(u)}$. Then $nu-\phi(u)$ increases strictly through $n+1$ turns. This gives $n+1$ simple circle roots of $W_n$, counting $1$ once. Since $W_n'(1)=n-7$ and $W_n(\rho)<0$, the remaining roots are $\alpha_n\in(1,\rho)$ and $a_n=1/\alpha_n$ by reversal. At each fixed $1<x<\rho$, $W_n(x)>0$ eventually, so $\alpha_n\to\rho$. Its monic irreducible factor has constant term of modulus one and contains $a_n$ by the product of the root moduli. It cannot be quadratic since $2<\alpha_n+1/\alpha_n<3$. Thus $\alpha_n$ is Salem and the remaining factors are cyclotomic by Kronecker's theorem.

Write $B_n=\sum_{W_n(r)=0}c_r/(1-z/r)$, where
\[
 c_r=-\frac{4(1+r^s+r^t)}{rW_n'(r)},\qquad b_k=\sum_r c_r r^{-k}\quad(k\in\Z).
\]
The Taylor coefficients are integral since $W_n(0)=1$. The recurrence $W_n*b=0$ extends integrality backwards since the leading coefficient is $-1$. Expansion at infinity gives $b_{t-n-3}=4$ and $b_k=0$ for $t-n-3<k<0$. Also
\[
 c_{a_n}\longrightarrow\frac4{2\rho^{-2}+3\rho^{-3}}>1,
 \qquad c_{\alpha_n}=O(\alpha_n^{t-n})
\]
by differentiation, using $W_n'(\alpha_n)\sim-\alpha_n^nP'(\rho)$. At a circle root $r=e^{iu}$, $rW_n'(r)=Q(r)(\phi'(u)-n)$, so each circle coefficient is $O(1/n)$. This gives bounded cost in \eqref{row}. Restrict to $k\ge0$ and absorb the reflected term by the Poisson measure of Section~2. Here $s_i$ in the normalization is eventually zero.

The identity $Q+X^4=(X-1)P$ gives
\[
 N_n=n-4+\log_{\alpha_n}\big(1-(\alpha_n-1)\alpha_n^{-n}\big),
\]
so $\lfloor N_n\rfloor=n-5$ eventually. Put $D_n(z)=4P(z)(1+z^s+z^t)$. For fixed $m\ge1$,
\[
 Q^m\frac{D_n}{W_n}
 =D_n\sum_{j=0}^{m-1}Q^{m-1-j}P^j z^{nj}
 +\frac{D_nP^m z^{mn}}{W_n}.
\]
In this example choose the center $n-3$ instead of $\lfloor N_n\rfloor$. The bounded change preserves the upper and lower amplitude bounds with adjusted constants. Since $Q=z^3P(1/z)$ and $W_n*b=0$,
\[
 (P(E)b)_{j+n-3}=(Q*b)_{j+n}=(P*b)_j\qquad(j\ge3-n).
\]
The first expression uses only nonnegative input indices. Put $k_-=t-n-3+3(m+1)$. For $k_-<k<mn$, the finite sum agrees at index $k$ with $Q^m*P*b$. All backward shifts reach only the Taylor row or its zero padding, and the remainder starts at $mn$. At $k_-$ the leading shift of $Q^mP$ first reaches $b_{t-n-3}=4$. At $mn$ the constant coefficient of $D_nP^m/W_n$ enters. Thus the bilateral convolution minus the finite sum at the two endpoints is respectively $4(-1)^m$ and $4(-1)^{m+1}$. Since $1-\delta>1/2$ and $N_n=n+O(1)$, the whole window $[-N_n/2,(m-1/4)N_n]$ lies strictly between these endpoints eventually. We may therefore take the local lists directly, with no differences. The block origins are $jn+\{0,s,t\}$ with fixed shifts. The first list records $s,t$ up to fixed shifts.

\begin{figure}[htbp]
\centering\includegraphics[width=.99\linewidth]{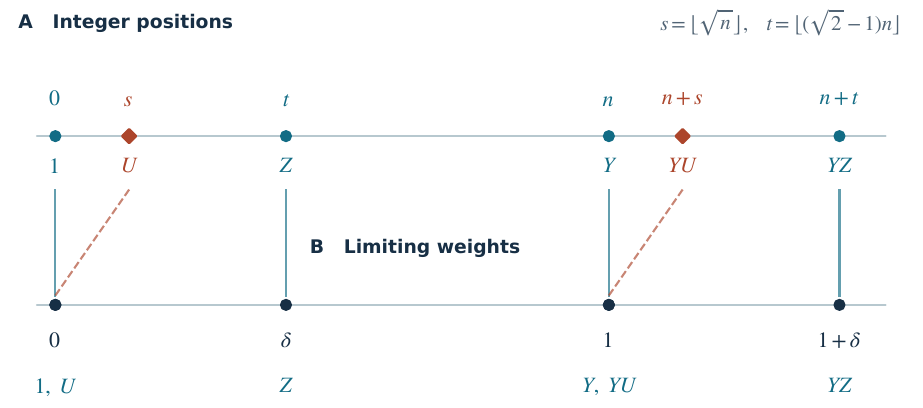}
\caption{Positions in the running example before and after division by $N_n\sim n$. The two terms at weight one remain distinct monomials $Y$ and $YU$. Fixed shifts within each block contribute powers of $X$. Horizontal distances are schematic.}\label{fig:positions}
\end{figure}
A fixed relation $d+bs+ct+jn=0$ holding infinitely often gives $c=j=0$ by division by $n$ and irrationality of $\delta$, then $b=d=0$. Our choice thus gives a free group on $1,s,t,n$, with variables $X,U,Z,Y$ of weights $0,0,\delta,1$. Figure~\ref{fig:positions} shows why the unbounded shift $s$ survives within a weight-zero coefficient.

\subsection{Measures and homogeneous coefficients}
Pass to limits on the countably many characters, testing $\eta_i$ in the tame case and $-\xi_i$ in the padded case, with $X^u=z^{-u_i}$. As in Lemma \ref{filter}, finite relations and the variation bound give a measure $\nu$ on $K$. Thus the coefficient at $u$ is $\int X^{-u}\,d\nu$, corresponding to the original moment at $u_i$. Write $\Pi_p$ for projection retaining just coefficients of weight $p$. It is convolution with the character $\chi_p$ times Haar measure on ${H_0}$, where $\chi_p$ corresponds to $p\in\Gamma$. Write $\pi:K\to K_0$ for restriction, with kernel ${H_0}$.

We call $K_0$ the base and use its probability Haar measure $m_{K_0}$. The pushforward $\pi_*\mu(E)=\mu(\pi^{-1}E)$ satisfies $|\pi_*\mu|\le\pi_*|\mu|$. We use the latter, the projected variation, to control cancellation. The sign convention distinguishes two operations. In the measure construction, testing $X^{-u}$ gives the original moment of $z^{u_i}$. In algebraic specialization it is $X^u$ itself that maps to $z^{u_i}$.

In the padded case, let $B_{m,p}$ be the group polynomial formed by positions of weight $p<m$ in \eqref{os2}. Multiplying the measure by $Q^m$ corresponds to backward convolution. Fix any $u\in\mathcal G$ of weight $p<m$. Its representative and the finitely many shifts in the convolution lie in $[-MN_i,MN_i]$ for some fixed $M$, and $u_i<\lfloor mN_i\rfloor$ eventually. In \eqref{os3} the convolved exponential tends to zero since $\alpha_i^{u_i}Q(1/\alpha_i)^m\to0$. If $u$ is absent from the finite list, eventual separation from every listed position makes the integer coefficient zero. Otherwise it is the recorded coefficient. Thus the identity holds at every character of weight $p$, including positions in the zero extension. The threshold may depend on $u$. Negative weights of $\nu$ vanish already by \eqref{os3}. We obtain
\[
 \Pi_p\nu=f_p\,dm_K,\qquad f_p=B_{m,p}/Q^m\quad(0\le p<m).
\]
Here $Q$ has no root on the unit circle. The measure $\pi_*|\nu|$ is absolutely continuous over base Haar in this case. Indeed, on a base null set every projected component restricts to zero, and restriction commutes with each projection. Fourier uniqueness gives zero restriction of the measure. We set $\nu_b=\nu$.

In the tame case let $L_m$ be the group polynomial of the differences. For $-1/2<p<m-1/4$ choose one covering neighborhood containing $p$ and take the singleton list $B_{t,i}$ there, keeping only terms of weight $p$ to form $B_{m,p}$. If its center differs from $p$ the list contributes zero. Every representative of weight $p$ lies eventually in that neighborhood, including after finitely many shifts of weight zero. Hence the actual filtered list at weight $p$ equals $L_m B_{m,p}$ in the group ring. For a character absent from this product the filtered coefficient is eventually zero by separation from its finite support, using the same local identity. Testing moments gives
\[
L_m Q^m \Pi_p\nu=L_m B_{m,p}\,dm_K.
\]

Remove from $\nu$ the restriction over a base Haar-null set supporting the singular part of $\pi_*|\nu|$, and call the remainder $\nu_b$. The deleted set is the inverse image of a base null set. It is invariant under translation by $H_0$ and has zero $m_K$-measure. Hence projection commutes with restriction and the right side of the preceding identity is unchanged. By averaging translates along ${H_0}$ we have $\pi_*|\Pi_p\nu_b|\le\pi_*|\nu_b|$. The latter measure is absolutely continuous, so the zero set of $L_m$ on the base has zero projected variation. Indeed, each nonzero shift defines a character mapping base Haar onto circle Haar. Cancelling gives, for $0\le p<m-1/4$,
\[
\Pi_p\nu_b=f_p\,dm_K,\qquad f_p=B_{m,p}/Q^m.
\]

In both cases $f_p$ is independent of $m$ by Fourier uniqueness after multiplication by a power of $Q$. The nonnegative weights $p$ for which $f_p\ne0$ form a locally finite set. Indeed, a single sufficiently large $m$ covers any given bounded interval of nonnegative weights with a finite list. We use the formal series $f=\sum_{p\ge0}f_p$ with multiplication by convolution in the weights, setting $f_p=0$ for negative $p$ regardless of the Fourier coefficients of $\nu_b$ at negative weights.

\run{A measure supported on a graph}
At a circle atom the shifted filter multiplies the mass by $r^{3-n}P(1/r)=r^{-n}Q(r)=P(r)$. The Poisson term after filtering has variation at most $3|c_{\alpha_n}|=o(1)$ and disappears in the limit. Thus the atom at $r^{-1}$ has mass $P(r)c_r$ and lifts to $(r,r^s,r^t,r^n)$. Write $\psi=Q/P$. The limit of the circle terms is
\[
 d\nu=\frac{4P(X)}{Q(X)}(1+U+Z)\,dm(X)\,dm(U)\,dm(Z)\,
 \delta_{\psi(X)}(dY),
\]
where $m$ is circle probability Haar measure and the last factor is a point mass. Indeed $r^n=\psi(r)$ exactly. The derivative formula above gives the displayed density at the lifted points divided by $n-\phi'(u)$. Replacing this divisor by $n+1$ costs $O(1/n)$ in total variation.

To verify equidistribution on the first three coordinates, test a fixed character of frequency $k=d+bs+ct$. Cyclic spacings of the angles are $2\pi/n+O(n^{-2})$ by the mean value theorem. Relabeling the average $S$ of $e^{iku}$ by one step gives
\[
 (1-e^{2\pi i k/n})S=O(|k|/n^2).
\]
If $c\ne0$ the prefactor tends to $1-e^{2\pi i c\delta}\ne0$. If $c=0$, comparison with the equally spaced $(n+1)$-grid starting at zero has error $O(|k|/n)=o(1)$ by summing the spacing errors. For a nontrivial character in this case $0<|k|<n+1$ eventually. Density now gives the stated weak limit.

The graph has Haar measure zero in $\T^4$, yet the projection of $|\nu|$ onto $(X,U)$ has density $4\int_{\T}|1+U+Z|\,dm(Z)$ between $4$ and $12$ (test against $\overline Z$ for the lower bound). Hence $\nu_b=\nu$. Removing the singular part relative to full Haar would erase the whole example.

Testing with $X^{-d}U^{-b}Z^{-c}Y^{-j}$ contributes $(P/Q)^j$ from the last coordinate. Only $c=0,1$ occur, so nonnegative weight on this support means $j\ge0$. With
\[
 A=\frac{4P(X)(1+U)}{Q(X)},\qquad B=\frac{4PZ}Q,\qquad R=\frac{PY}Q,
\]
the only nonzero components of nonnegative weight are
\[
 \boxed{f_j=AR^j,\qquad f_{j+\delta}=BR^j\quad(j\ge0).}
\]
The expansion is formal in weight. The measure also has negative components, and $|R|=1$ on the torus.

\subsection{Truncation on the original integer indices}
In the tame case we need a lower endpoint before division by $Q^m$.

Fix $m$. Take $\delta_m>0$ with $3\delta_m<1/2$ and no strictly negative limiting positions of the actual filtered list in $(-3\delta_m,0)$. The interval lies strictly inside the available window. Terms with sublinear negative indices have weight zero and are retained. Put $a^{(m)}=L_{m,i}*b'_i$. On $[-2\delta_mN_i,-\delta_mN_i]$ it is bounded, integral and annihilated by $Q^m$ eventually. A sequence of nonzero entries in the middle third would, by centering and diagonal extraction at distances tending to infinity from both endpoints, give a bounded nonzero bi-infinite integer solution. The invertible companion matrix has no eigenvalue of modulus one, even for repeated factors. Such a solution is impossible. Hence the whole middle third is exactly zero eventually.

Set all entries to zero to the left of a point well inside this gap and denote the resulting Laurent series by $R_{m,i}$. No new terms of $Q^mR_{m,i}$ occur at the cut since the zero interval exceeds $3m$. In the padded case put $R_{m,i}=R_i$.

\begin{lemma}[Finite truncation]\label{trunc}
Fix $m$ and $0<r<m-1/4$ avoiding all limiting positions in the finite lists for this $m$. For all sufficiently large $i$,
\begin{equation}\label{cut}
 Q^mR_{m,i}\equiv L_{m,i}\left(\sum_{0\le p<r}Q^m f_p\right)_i
 \quad\text{through }\lfloor rN_i\rfloor .
\end{equation}
The subscript on the parentheses denotes specialization. The congruence means equality at every Laurent index up to the indicated one. Uniformly for $j/N_i$ in any fixed compact subinterval of $(0,\infty)$,
\begin{equation}\label{grow}
 [z^j]R_{m,i}=c_iL_{m,i}(1/\alpha_i)\alpha_i^j+O_m(1).
\end{equation}
In particular, the coefficient of $\alpha_i^j$ is bounded above and away from zero for fixed $m$.
\end{lemma}
\begin{proof}
In the tame case we return to the local integer identities of Lemma~\ref{filter}. Fix a retained weight $p$ and a covering interval containing it. Every term in the product $L_m B_{m,p}$ lies in this interval after scaling for all sufficiently large $i$, because the extra shifts have weight zero. Conversely every actual filtered term of weight $p$ eventually lies there. The local identity therefore identifies the two lists at weight $p$ after collecting coincident positions. On an overlap the two singleton lists at weight $p$ have the same product with $L_m$. They agree since $L_m\ne0$ and the group ring is a domain. We retain the factor $L_m$ on both sides of the identity on the original indices. Cancellation on the base in the measure argument was used only to identify $B_{m,p}=Q^m f_p$. Every fixed equality or inequality between positions in these finite lists holds eventually for the representatives. The cut in the tame case removes all strictly negative weights and retains every offset of weight zero, including negative indices $o(N_i)$. As $r$ avoids the limiting positions, its cutoff retains or excludes each block in its entirety. In the padded case the same conclusion follows directly from the lists in \eqref{os2}. This proves \eqref{cut}.

For \eqref{grow} use \eqref{os1} in the padded case. In the tame case all shifted arguments of $b'_i$ are eventually positive, since $\deg L_{m,i}=o(N_i)$. The measure term contributes $O_m(1)$ by the bounds on $\|\eta_i\|$ and $\|L_{m,i}\|_1$. The two-sided bound on the absolute growing amplitude follows from the estimate for $L_{m,i}(1/\alpha_i)$.
\end{proof}

\section{From a simple pole to a finite relation}\label{relation}
Let $\Lambda$ be the additive monoid generated by $1$ and the nonnegative support of $f$, including $0$. Thus it consists of finite sums, including the empty sum. It is locally finite because the positive generators are locally finite and bounded away from zero. This differs from $\Gamma_{\ge0}$, which may be dense. We write $\Filt$ for a formal multiplier and $\Filt_*$ for the completed series of corrections.

\begin{lemma}\label{pole}
The fraction $f_0$ has a simple pole at $Q$. There is a series $\Filt_*$ supported on $\Lambda$ with homogeneous coefficients such that
\[
 \Filt_{*,0}=Q,\qquad \Filt_{*,p}\in\mathcal O,\qquad (\Filt_*f)_p\in\mathcal O.
\]
At $p>0$ the coefficient chosen is zero if $(\Filt_{*,<p}f)_p$ is regular and is $-(\Filt_{*,<p}f)_p/f_0$ otherwise.
\end{lemma}
\begin{proof}
\emph{Evaluation at the small root.}
Let $B$ be a fixed homogeneous integral group polynomial of weight $p$ prime to $Q$. We claim that
\[
 |B_i(\xi)|=\exp(-p\gamma N_i+o(N_i))\qquad(\xi\in\{a_0,1/\alpha_i\}),
\]
where each equality is understood on the logarithmic scale. Factor off a monomial of weight $p$. Group the remaining exponents by constant differences, writing the result on specialization as $\sum_v z^{v_i}b_v(z)$ with $v_i=o(N_i)$ and fixed integral Laurent polynomials $b_v$. Order the finitely many $v_i$ increasingly. Their successive gaps tend to infinity. At least one $b_v(a_0)$ is nonzero, since otherwise $Q$ would divide all $b_v$. The first group with $b_v(a_0)\ne0$ dominates the sum at $a_0$. Its modulus is $\exp(o(N_i))$ in both directions. The derivative of the weight-zero sum on a fixed small positive interval about $a_0$ is at most $\exp(o(N_i))$. The estimate at $1/\alpha_i$ follows from the exponential closeness of the two arguments. In particular clearing a fixed denominator of weight zero prime to $Q$ changes logarithmic estimates by $o(N_i)$.

\emph{Specializing fractions.}
For each of the finitely many regular homogeneous fractions used in a step, remove a monomial of its weight. Cancel powers of $Q$ in the remaining base fraction. Its denominator is a base polynomial prime to $Q$, so the estimate just proved makes it nonzero at $1/\alpha_i$ eventually. The numerator need not be prime to $Q$. After the monomial is removed its value is at most $\exp(o(N_i))$ by the triangle inequality, since all its exponents are $o(N_i)$. Thus a regular homogeneous fraction of weight $u$ has absolute value at most $\exp(-u\gamma N_i+o(N_i))$ at $1/\alpha_i$. Two presentations give the same value eventually by specialization of the finite cross-product identity. We use $\Filt_i(1/\alpha_i)$ for this evaluation of a finite sum. Before comparing Laurent coefficients we clear a common denominator.

\emph{One step of the induction.}
Let $p'$ be the successor of $p$ in $\Lambda$. Suppose $\Filt =\sum_{u\in\Lambda,\,u\le p}\Filt_u$ has homogeneous parts regular at $Q$, that $(\Filt f)_q$ is regular for $q<p$, and that
\[
 |\Filt_i(1/\alpha_i)|\le\exp(-p\gamma N_i+o(N_i)).
\]
We show that $(\Filt f)_p$ has at most a simple pole. If it is regular the displayed bound improves with $p'$ in place of $p$.

Choose one $A\in\Z[{\mathcal G}_0]$ prime to $Q$ so that $\widetilde{\Filt} =A\Filt$ has integral parts. Such a choice is possible by removing a monomial of the given weight from each $\Filt_u$ and cancelling powers of $Q$ in the base field. The preceding estimate applies to $A$. In the rest of this step write $N=N_i$, $\alpha=\alpha_i$. Choose an integer $m>p'+3$ and an admissible cutoff $r$ in Lemma \ref{trunc} with $p'+1<r<m-1/4$. Multiply \eqref{cut} by $\widetilde{\Filt}_i$ and divide by $Q^m$ as Laurent series bounded below. This is valid through $\lfloor p'N\rfloor$, because the least exponent of the multiplier is at least $-o(N)$ and $Q(0)=1$.

For $q\in\Lambda$ with $q\le p$ the numerator of the block at $q$ is
\[
 B_q=L_m\sum_{\substack{u\in\Lambda\\u\le q}}\widetilde{\Filt}_u(Q^m f_{q-u})\in\Z[{\mathcal G}].
\]
Since $B_q=Q^m L_m A(\Filt f)_q$, regularity for $q<p$ gives $Q^m\mid B_q$ in the group ring. The quotient is homogeneous of weight $q$, as $Q$ has weight zero. Its specialization is therefore supported at $qN+o(N)$. Fix $0<\delta_1<\delta_2<p'-p$ and test at $k=\lfloor pN\rfloor+l$ with $\delta_1\le l/N\le\delta_2$. The earlier polynomial quotients have ended. Every later block in the finite product has weight at least $p'$, and the expansion of $1/Q^m$ at zero has no negative powers. Thus, throughout this interval,
\[
 [z^k](\widetilde{\Filt}_i R_{m,i})
 =[z^l]\frac{z^{-\lfloor pN\rfloor}(B_p)_i}{Q^m}.
\]
In particular the tested coefficient of $\widetilde{\Filt}_i R_{m,i}$ is zero if $(\Filt f)_p$ is regular.

Otherwise let $b$ be the pole order of $(\Filt f)_p$. The factor $L_m$ is prime to $Q$ because each specialized difference is nonzero at $a_0$. Thus $B_p=Q^{m-b}J$ with $Q\nmid J$. Put $J_i^\circ=z^{-\lfloor pN\rfloor}J_i$. The estimate above gives $|J_i^\circ(a_0)|=\exp(o(N))$ with a two-sided bound. Partial fractions give
\[
 [z^l]\big(J_i^\circ/Q^b\big)=\rho^l H_i(l)+O\big(\exp(-\gamma l/2+o(N))\big),
 \qquad [l^{b-1}]H_i=\frac{J_i^\circ(a_0)}{(b-1)!\,(-a_0 Q'(a_0))^b},
\]
where $H_i$ is a polynomial of degree $b-1$. Indeed the principal term at $a_0$ comes from $(1-z/a_0)^{-b}$, and the other two poles have modulus $\sqrt\rho$. Each of the finitely many numerator shifts is $o(N)$, so all Laurent polynomial parts have ended at the test indices.

For a monomial of the cleared multiplier of weight $u\le p$, the argument of $R_{m,i}$ in the convolution at $k$, divided by $N$, is $p-u+l/N+o(1)$. Keeping $l/N$ in the indicated compact interval puts all these finitely many arguments in a single compact subinterval of $(0,\infty)$. Thus \eqref{grow} gives
\[
 [z^k](\widetilde{\Filt}_i R_{m,i})=
 c_i L_{m,i}(1/\alpha)\alpha^k\widetilde{\Filt}_i(1/\alpha)+O(1).
\]
The error uses the fixed absolute coefficient sum of the cleared multiplier. After division by $\rho^l$, the main term is independent of $l$ up to exponentially small error. Indeed its factor preceding $(\alpha/\rho)^l$ is at most $\exp(o(N))$ by the inductive bound, while $(\alpha/\rho)^l=1+O(\exp(-\gamma N+o(N)))$. All other divided errors are exponentially small on the chosen interval. If $b\ge2$, choose $l$ so that $l,\ldots,l+b-1$ all lie in the test interval, possible since $b\le m$ is fixed. Taking $b-1$ forward differences gives an exponentially small quantity equal to $(b-1)!$ times a leading coefficient of magnitude $\exp(o(N))$, a contradiction.

In the regular case the tested coefficient is zero. Taking $l/N\to\delta$ for fixed $0<\delta<p'-p$ and undoing $A_i(1/\alpha)$ gives
\[
 \limsup_i N_i^{-1}\log|\Filt_i(1/\alpha_i)|\le-\gamma(p+\delta)
\]
since $|c_i L_{m,i}(1/\alpha_i)|$ is bounded below. Now let $\delta$ approach $p'-p$. No common lower bound for the gaps is required.

\emph{Construction of the series.}

First apply this test with $\Filt =1$ and $p=0$. Regularity would give exponential decay for the constant $1$, so $f_0$ has a simple pole.

Restart with $\Filt =Q$ at $p=0$. Then $Qf_0$ is regular, so the improved bound holds at the next position. At a later weight $p$, apply the step to the multiplier already constructed at weights below $p$. If $(\Filt f)_p$ has a pole, add $-(\Filt f)_p/f_0$ to $\Filt$ at weight $p$. Both poles are simple, so the correction is regular. By homogeneity and the evaluation estimate it has size at most $\exp(-p\gamma N_i+o(N_i))$ at $1/\alpha_i$. It cancels the current residual exactly. Apply the regular case at the same position to advance. If the residual was regular to begin with, take the new coefficient to be zero. Each step uses only finitely many earlier positions. The clearing factor $A$ is used solely in the comparison and is never included in $\Filt_*$.
\end{proof}

\subsection{The arithmetic bound for selected minors}
Let $\mathcal R=\Z[{\mathcal G}]$. We work over its fraction field. Consider the Hankel matrix with entries $f_{p+q}$ for $p,q\in\Gamma_{\ge0}$. Its entries depend only on the sum of their indices. The column cone is $\Gamma_{\ge0}$. We call a set downward closed if it contains $p-u$ whenever it contains $p$ and $u\in\Lambda$ with $u\le p$. Only subtraction by elements of $\Lambda$ is required. Greedy selection retains a row exactly when it increases the rank of the rows already retained, and likewise for columns.

\begin{lemma}\label{pivot}
Let $I,J$ be finite downward closed subsets of $\Gamma_{\ge0}$. If the rectangle on $I,J$ has rank $r>0$, select independent rows and columns greedily in increasing order on each axis. Their intersection $H'$ satisfies
\[
 0\ne Q^{2r}\det H'\in\mathcal R,\qquad
 \frac1r\int_K\log|\det H'|\,dm_K\ge -2\log\rho.
\]
\end{lemma}
\begin{proof}
For two such sets $I,J$ form $H_{p,q}=f_{p+q}$, ordered increasingly. On each axis use the triangular matrix $L_{p,p'}=\Filt_{*,p-p'}$ with missing indices given coefficient zero. Then
\[
(L_I H L_J^{\mathsf T})_{p,q}
= (\Filt_*^2f)_{p+q}
-\sum_{u>p}\Filt_{*,u}(\Filt_*f)_{p+q-u}
-\sum_{v>q}\Filt_{*,v}(\Filt_*f)_{p+q-v}.
\]
Here negative indices of the formal series are zero, independently of the Fourier coefficients of $\nu_b$ at negative weights. The two omitted tails cannot intersect since $u>p,v>q$ implies $u+v>p+q$. Thus every entry is regular at $Q$. This replaces the ordinary divided-difference identity without summing over the infinitely many elements of a dense interval.

Select independent rows greedily in increasing order over the fraction field, and do the same independently for columns. If the rank is $r$, the resulting square intersection $H'$ is nonsingular. Every skipped row is a combination of earlier selected rows, and similarly for columns. On the selected intersection the two triangular operations therefore induce triangular operations with the same diagonal $Q$. In matrix notation write $H=P_1 H' P_2^{\mathsf T}$, where the two interpolation matrices record the expressions of all rows and columns in their selected bases. Their selected rows form identities. Restricting $L_I P_1$ and $L_J P_2$ to the selected rows gives lower triangular matrices with diagonal $Q$. The determinant of the selected block of the transformed rectangle is exactly $Q^{2r}\det H'$. Interpolation coefficients need not be regular and their sizes play no role.

The original entries have only $Q$ denominators. Regularity therefore proves integrality. Successive applications of Jensen's formula give $m(F)\ge0$ for nonzero integral $F$, by taking a leading coefficient in each variable. The finitely many exponents in the determinant and $X$ generate a finite-rank free group, and Haar projects to Haar on its dual. Since $m(Q)=\log\rho$, the asserted bound follows.
\end{proof}

\begin{remark}
The closure condition matters even for one entry. Take the formal series $f=(Q-Y)^{-1}$ with $Y$ of weight one. Then $f_j=Y^j/Q^{j+1}$ for $j\ge0$. In $\Gamma=\Z$, $\Lambda=\Z_{\ge0}$, taking $I=J=\{1\}$ gives $Q^2 f_2=Y^2/Q$, which is not integral. Closing both sets gives $\{0,1\}$ and the greedy choice takes $f_0=1/Q$ instead. This example tests the algebraic assertion alone.
\end{remark}

\subsection{An analytic upper bound allowing singular measures}

\begin{lemma}\label{decay}
Let $I,J\subset\Gamma_{\ge0}$ be sets of size $r\ge1$, and put
$F=(f_{p+q})_{p\in I,q\in J}$. Take a real trigonometric polynomial
$0<a\le1$ on $K$ and a trigonometric polynomial $P_0$. Write
\[
 a=\sum_{u\in U}a_u,\qquad a_u(xy)=a_u(x)\chi_u(y)\quad(y\in {H_0}),
\]
where $U$ is the finite set of weights occupied by $a$. Let $R\ge0$ bound the weights of $P_0$ from above. Put
\[
 \begin{aligned}
 I_0&=\{p\in I:p>R,\ p-u\in I\text{ for every }u\in U\},\\
 \eta&=1-|I_0|/r,\qquad E=\|a\nu_b-P_0\,dm_K\|,\qquad B\ge\|\nu_b\|,\\
 L(a)&=-\int_K\log a\,dm_K .
 \end{aligned}
\]
For every $0<t\le1$,
\begin{equation}\label{finitebound}
 \boxed{\displaystyle
 \frac1r\int_K\log|\det F|\,dm_K
 \le L(a)+\eta\log(1/t)+
 \log\big(\sqrt{1-\eta}\,E+tB\big).}
\end{equation}
The right side is independent of $J$ and of the dimension of the group. There exist downward closed $I$ with $|I|\to\infty$ for which the left side tends uniformly to $-\infty$.
\end{lemma}

\begin{proof}
Write $\|\cdot\|_{\rm tr}$ for the sum of singular values. A matrix density is an entrywise density. Variation in trace norm is the supremum over finite measurable partitions of the sum of the trace norms of the matrix masses. First, for any finite row and column sets $A,C$ and measure $\zeta$, if
$(\Pi_{p+q}\zeta)_{A,C}$ has matrix density $M$ relative to Haar, then
\begin{equation}\label{trace}
 \int_K\|M(x)\|_{\rm tr}\,dm_K(x)\le\sqrt{|A||C|}\,\|\zeta\|.
\end{equation}
Indeed, this matrix measure is the pushforward by $(x,y)\mapsto xy$ of
\[
 (\chi_p(y)\chi_q(y))_{A,C}\,d\zeta(x)\,dm_{H_0}(y).
\]
Its matrix factor has rank at most one and trace norm $\sqrt{|A||C|}$. Pushforward cannot increase variation for this norm, and the variation of a measure with density is the integral of the norm of the density. Equivalently, pair with measurable matrices of operator norm at most one and use trace duality. In particular $\int\|F\|_{\rm tr}\le r B$.

For each $x$ compress multiplication by $a(xy)$ on $L^2({H_0})$ to the characters indexed by $I$. This means multiplying and then projecting orthogonally back onto that span. The resulting matrix is
\[
 T(x)_{p,p'}=\int_{H_0} a(xy)\overline{\chi_p(y)}\chi_{p'}(y)\,dm_{H_0}(y)
 =a_{p-p'}(x),
\]
with absent components zero. It is positive definite with operator norm at most one. If $\psi_j$ is an orthonormal eigenbasis in that subspace, scalar Jensen gives
\[
 \log\det T(x)\ge
 \sum_{j=1}^r\int_{H_0} |\psi_j(y)|^2\log a(xy)\,dm_{H_0}(y)
 =r\int_{H_0}\log a(xy)\,dm_{H_0}(y).
\]
The equality follows from $\sum_j|\psi_j(y)|^2=\sum_{p\in I}|\chi_p(y)|^2=r$. Integration in $x$ gives a lower bound of $-rL(a)$.

For any $s$ the projection identity is
\[
 \Pi_s(a\nu_b)=\sum_{u\in U}a_u\Pi_{s-u}\nu_b .
\]
This follows either by characters or by moving $a_u$ through convolution. If $p\in I_0$ and $q\in J$, each $p-u$ belongs to $I$, so $p-u+q\ge0$. Also $p+q>R$. Consequently
\[
 (TF)_{p,q}\,dm_K=\Pi_{p+q}(a\nu_b-P_0\,dm_K).
\]
No negative moment has been set to zero here. Applying \eqref{trace} to precisely these entries gives
\[
 \int\|(TF)_{I_0,J}\|_{\rm tr}\,dm_K\le r\sqrt{1-\eta}\,E .
\]
For the remaining rows, orthogonal restriction and $T$ are contractions, so the corresponding bound is $rB$.

Let $S_t$ be diagonal with entries one on $I_0$ and $t$ elsewhere. By extending the two row blocks by zeros and using the triangle inequality,
\[
 r^{-1}\int\|S_tTF\|_{\rm tr}\,dm_K
 \le\sqrt{1-\eta}\,E+tB .
\]
The geometric mean of singular values is at most their arithmetic mean. Applying this pointwise and then scalar Jensen to the integral yields
\[
 r^{-1}\int\log|\det(S_tTF)|\,dm_K
 \le\log\big(\sqrt{1-\eta}\,E+tB\big).
\]
Subtract the two determinant contributions, using $\det S_t=t^{r\eta}$. This proves \eqref{finitebound}, including the extended value $-\infty$ by truncation. The positive part on the left is integrable by \eqref{trace}.

\smallskip
\noindent\emph{Choosing the cutoff.}
For every $\epsilon>0$ we can achieve $L(a)\le\epsilon$ and $E\le\epsilon$. Write $\nu_b=g\,dm_K+\sigma$ with $\sigma$ singular. Choose $0<d<1/4$ with $2d\|\sigma\|\le\epsilon/4$ and $2d\le\epsilon/2$. Choose a compact Haar-null set $C$ carrying all but $\epsilon/4$ of $|\sigma|$, and an open neighborhood $O$ of $C$ with $m_K(O)\log(1/d)\le\epsilon/2$. Take a continuous function in $[3d/2,1-d/2]$ equal to its lower endpoint on $C$ and upper endpoint off $O$. Approximate it uniformly within $d/2$ by a real trigonometric polynomial $a$. Then $d\le a\le1$, $a\le2d$ on $C$, and $a\ge1-d$ off $O$. Hence
\[
 L(a)\le m_K(O)\log(1/d)+2d\le\epsilon,\qquad
 \|a\sigma\|\le 2d\|\sigma\|+\epsilon/4\le\epsilon/2.
\]
Approximate $ag$ in $L^1$ within $\epsilon/2$ by $P_0$. This proves both claims.

\smallskip
\noindent\emph{Choosing the rows.}
For an integer $M\ge1$ choose a finite nonempty $A\subset\Gamma/\Z$ whose union with its translates by the negatives of $U$ and $\Lambda\cap[0,M]$ modulo one has size at most $(1+1/M)|A|$. In the finitely generated group of these shifts take the whole torsion part times a large box in the free part. Explicitly, if the free rank is $d_0>0$ and all shifts have coordinate magnitudes at most $R_0$, a box of side $n$ suffices when $(1+2R_0/n)^{d_0}\le1+1/M$.

Lift $A$ to all representatives in $[0,M)$ and close downward to form $I$. Before closure there are $M|A|$ points. Repeated subtractions collapse to a single member of $\Lambda\cap[0,M]$, so at most $|A|$ extra points occur. The original points with $p\le R$ number at most $(\lfloor R\rfloor+1)|A|$. For each $u\in U$, at most $\lceil|u|\rceil |A|$ original points leave the interval under subtraction of $u$, and at most $|A|$ have a shifted residue outside $A$. Counting every extra point as exceptional gives
\begin{equation}\label{rows}
 M|A|\le r\le(M+1)|A|,\qquad
 \eta\le\frac{C(U,R)}{M},\qquad
 C(U,R)=2+\lfloor R\rfloor+\sum_{u\in U}(1+\lceil|u|\rceil).
\end{equation}
To obtain one sequence working for all fixed cutoffs, include the first $M$ elements of an enumeration of $\Gamma$ among the shifts, in place of $U$ if desired. Then \eqref{rows} holds eventually for each fixed $U,R$. First fix the cutoff and $t$, then increase $M$. The upper limit in \eqref{finitebound} is at most $\epsilon+\log(\epsilon+tB)$. Letting $\epsilon,t$ decrease to zero proves the assertion.
\end{proof}
\begin{prop}\label{finite}
There exist finite integral group polynomials $U',V'$ with $V'\ne0$ and $V'f=U'$.
\end{prop}
\begin{proof}

We need one finite set of dependent rows on the full column cone. The rank of the whole matrix can be infinite.

Take $B=\max(1,\|\nu_b\|)$, or any larger upper bound. The cutoff construction with $\epsilon=1/8$ gives $E,L(a)\le1/8$. For the arithmetic application no enumeration and no subsequent limiting argument is required. Use
\[
 t=(8B)^{-1},\qquad M\ge\lceil4C(U,R)\log(8B)\rceil .
\]
Equations \eqref{finitebound} and \eqref{rows} imply, simultaneously for every choice of $J$,
\begin{equation}\label{strict}
 \frac1r\int_K\log|\det F|\,dm_K
 \le \frac38-\log4<-2\log\rho .
\end{equation}
Indeed $\rho<4/3$ and $e^{3/8}<2$ give $e^{3/8}/4<1/2<\rho^{-2}$. The margins do not depend on the measure or group. 

If the rows in this $I$ were independent over the fraction field on the full cone of columns, the column vectors would span the entire $r$-dimensional space. Finitely many would already witness full row rank. Close those columns downward, which adds only finitely many by local finiteness of $\Lambda$. Lemma \ref{pivot} retains all rows and selects $r$ nonnegative columns $J$. The selected columns need not be downward closed. The arithmetic lower bound concerns the original minor on $I,J$, to which the analytic estimate applies without any restriction on the column spacings. This contradicts \eqref{strict}.
We thus have a finite relation $\sum_p A_p f_{p+q}=0$ for all $q\in\Gamma_{\ge0}$, with coefficients in the fraction field, not all zero. Clear the field denominators before projecting to a common homogeneous degree. In column $q$, group the coefficients of row $p$ by weight $b-p$, so each group contributes at weight $b+q$. Distinct weights cannot cancel because the residual $Q$ denominators have weight zero. Keep a nontrivial group and shift by a monomial to set $b$ to the largest retained row index. The sum $V$ of the surviving coefficient polynomials has least weight zero and cannot vanish since these weights are distinct. More explicitly, let $V_{b-p}$ be the retained part for row $p$, with missing parts zero. For every nonnegative column,
\[
 (Vf)_{b+q}=\sum_p V_{b-p}f_{p+q}=0\qquad(q\in\Gamma_{\ge0}).
\]
All terms left in $Vf$ have weight in $[0,b)$, so local finiteness leaves only finitely many. Multiply both sides by one fixed power of $Q$ to make those terms integral, obtaining $V^\prime f=U^\prime$ as claimed.
\end{proof}

\begin{remark}\label{size}
The numerical separation in \eqref{strict} is uniform, but the size of $I$ depends on the limiting measure. For example, on a two-dimensional torus with variables $X,Y$ of weights zero and one take the density $Q(X)^{-1}+Y^n$ with $n>0$. The variation is bounded independently of $n$. For $\Gamma=\Z$ and $\Lambda=\Z_{\ge0}$ the only downward closed row set of size $1\le r\le n$ is $I=\{0,\ldots,r-1\}$. With $J=n-I$ the Hankel matrix is diagonal up to column reversal with entries $Y^n$. Its logarithmic determinant is zero. Thus the norm alone cannot prescribe the matrix size in the analytic lemma. We need only one finite dependence after extraction.
\end{remark}

\run{Infinite rank and a finite dependence}
Here $\Gamma=\Z+\delta\Z$ is dense, while $\Lambda=\Z_{\ge0}+\delta\Z_{\ge0}$ has least positive member $\delta$. Choose arbitrarily many distinct $p_i\in\Gamma\cap(0,\delta)$ and put $q_i=\delta-p_i$. Since the only occupied weight in $(0,2\delta)$ is $\delta$,
\[
 f_{p_i+q_j}=B\,\mathbf1_{i=j}.
\]
Both index sets are downward closed. The normalized logarithmic determinant is $\log4$, since $|B|=4$ on the torus. Downward closure alone cannot give the decay in Lemma~\ref{decay}. The row sets constructed there include positions differing by one, and here $f_{q+1}=Rf_q$ for every $q\in\Gamma_{\ge0}$, including positions with zero coefficient.

In fact, write $H_p=(f_{p+q})_{q\in\Gamma_{\ge0}}$. Over the fraction field, for every finite $I\subset\Gamma_{\ge0}$,
\[
 \operatorname{rank}\{H_p:p\in I\}=\#\{p\bmod1:p\in I\}.
\]
The shift relation gives the upper bound. Take one representative per class and write $p=a+b\delta$ with integers $a,b$. The $b$'s are distinct. In a putative dependence take the largest $b_*$ with nonzero coefficient and test the column $q=M-b_*\delta$ for a sufficiently large integer $M$. The chosen entry is $AR^{a+M}\ne0$. All other participating rows have negative $\delta$ coefficient in $p+q$ and give zero. This proves the lower bound using the full set of columns.

\section{Reduction of the denominator}\label{red}
The finite relation allows a return to Laurent polynomials in finitely many variables. We need to know the first coefficient after all common factors have been cancelled.

\subsection{Descent to a finite lattice}

Choose a finitely generated subgroup $\mathcal L$ containing 1 and the supports of $U',V'$. It is free abelian. Divide the pair by its gcd in $\mathbb Z[\mathcal L]$ and shift both by the same monomial to make the denominator's least weight zero. Call the resulting pair $U,V$ and call $V$ the reduced denominator, up to normalization of its initial part. Here and below, support of a formal series is bounded below and meets bounded weight intervals in finite sets. This series ring is a domain because least nonzero parts multiply in a domain. Thus $Vf=U$, and $U$ also starts at zero since $f_0\ne0$.

Split $\mathcal L=\mathcal L_0\oplus\mathbb Z^k$, where $\mathcal L_0=\mathcal L\cap {\mathcal G}_0$. This is possible since the weight image is finitely generated and torsion-free. The element 1 is primitive in $\mathcal L_0$ since no integer sequence multiplied by an integer of absolute value greater than one can equal 1 eventually. Extend it to a basis. Put $B=\mathbb Z[\mathcal L_0]$, a Laurent unique factorization domain in the base variables $x=(X,x_2,\ldots)$. Let $\lambda$ be the vector of weights of the complementary basis. Its entries are rationally independent, so the remaining monomials $y^m$ have distinct weights $\lambda\cdot m$. The polynomial $Q$ is prime in $B$ by the rational-root test for the cubic and Gauss's lemma. The same divisibility test applies in larger exponent groups by separating cosets of the constant exponent subgroup.

Expansion by increasing weight expresses $f$ over $\operatorname{Frac}(B)$ on the additive monoid generated by the nonzero $y$ exponents of $U,V$. Each generator has strictly positive weight, so finitely many combinations occur below any bound. Among the monomials $y^m$, only $y^0=1$ has weight zero. All base monomials have weight zero. To verify integrality away from $Q$, multiply an individual coefficient by a power of $Q$ clearing its original denominator. A group polynomial in $\mathbb Z[{\mathcal G}]$ lying in $\operatorname{Frac}(\mathbb Z[\mathcal L])$ belongs to $\mathbb Z[\mathcal L]$ by clearing a denominator and separating cosets. Removing its $y$ monomial gives a coefficient in $B[1/Q]$ before this clearance.

For a prime $q$ in a unique factorization domain $B$, write $B_{(q)}$ for the fractions with denominator prime to $q$ and $v_q$ for the exponent of $q$ in a nonzero fraction. Write $\mathcal M$ for the monoid of exponents of the $y$ variables generated above. The map $m\mapsto\lambda\cdot m$ is injective. We claim that the correction series of Lemma~\ref{pole} also has exponents in $\mathcal M$. Its initial term is $Q$. If the earlier corrections have exponents in $\mathcal M$, each nonzero term of the next residual has exponent in $\mathcal M+\mathcal M=\mathcal M$. Outside its weight image the correction is zero. Inside it the prescribed division by $f_0$ changes only the base fraction. This proves the claim by induction in the locally finite weight order. After removing the $y$ monomials the coefficients belong to $B_{(Q)}$. Regularity descends since divisibility of a polynomial from the subgroup by $Q$ can be checked in the subgroup by the same coset argument. This proves the needed descent for both $\Filt_*$ and $\Filt_*f$. There is no need to descend an arbitrary choice of a regularizing series.

\begin{lemma}\label{initial}
Up to a signed monomial in the base variables the coefficient of weight zero of the reduced denominator $V$ is $Q(X)$.
\end{lemma}
\begin{proof}
Write $V_0$ for the coefficient of $y^0$. Choose one integer vector $h$ strictly positive on every nonzero exponent generator in the sense $h\cdot m>0$. In addition require that $h$ order the exponents of $V$ exactly as $\lambda$ does. All these finitely many strict inequalities hold for $\lambda$, so rational approximation followed by scaling suffices. If there are no such generators, take $h=0$. Introduce a new variable $T$ and substitute
\[
 y^m\longmapsto y^m T^{h\cdot m}.
\]
This shear sends $y_j$ to $y_j T^{h_j}$ and retains every $y$ variable. Let $A=B[y_1^{\pm1},\ldots,y_k^{\pm1}]$ and denote transformed objects by tildes. The polynomials $\widetilde U,\widetilde V$ belong to $A[T]$ and have nonzero constant terms. Series are well-defined in $T$ because only finitely many monomials enter each coefficient.

The shear is an automorphism after inverting $T$, with inverse given by $-h$. Coprimality persists on adjoining a Laurent variable by unique factorization, and neither transformed polynomial is divisible by $T$. Hence they are coprime in $A[T]$ and over $\operatorname{Frac}(A)[T]$. B\'ezout over that field and denominator clearance give
\[
 L\widetilde U+M\widetilde V=c,\qquad L,M\in A[T],\quad 0\ne c\in A.
\]
The constant $c$ need not be a unit.

Take representatives $p$ of the irreducibles of $B$ up to associates, using $Q$ for its class. Each stays prime in $A$. Work over $R=A_{(p)}$. For $p\ne Q$ take $E=1$, $F=\widetilde f$. For $p=Q$ take $E=\widetilde{\Filt}_*$, $F=\widetilde{\Filt_*f}$. In either case $E,F\in R[[T]]$ and
\[
 \widetilde U E=\widetilde V F.
\]
In the fraction field power series ring put $J=E/\widetilde V$, well-defined since $V_0\ne0$. Then $\widetilde U J=F$ and $cJ=LF+ME$. Consequently all coefficients of $J$ have valuations bounded below by $-v_p(c)$.

If $J$ is nonintegral, take the least positive $b$ with $p^bJ$ integral. Its reduction modulo $p$ is nonzero. Both $\widetilde U$ and $\widetilde V$ annihilate that reduction since $p^bF,p^bE$ vanish modulo $p$. The residue power series ring is a domain. Both polynomials must be divisible by $p$, contradicting coprimality. Thus $J$ is integral. Its constant term gives
\[
 v_p(V_0)\le v_p(E(0))=
 \begin{cases}0&p\ne Q,\\1&p=Q.\end{cases}
\]
Here $E(0)$ means evaluation at $T=0$. Since $U_0=V_0f_0$ is integral and $f_0$ has a simple pole, equality holds at $Q$. Thus $V_0$ is a signed base monomial times $Q$. Divide the pair by this unit. This proof also covers integer content primes.
\end{proof}

\begin{lemma}\label{inward}
Normalize $V_0=Q$. For all base phases $x$ (points of the base torus), all $\theta\in\T^k$ and every $s>0$,
\[
 V(x,e^{-s\lambda}\theta)\ne0 ,
\]
with multiplication and exponentiation taken coordinatewise.
\end{lemma}
\begin{proof}
Project $\nu_b$ to the dual of $\mathcal L$. Its variation projects absolutely continuously to the base because Haar measure projects to Haar measure under the surjective dual restriction. Disintegrate the variation over its base projection and include the polar factor and the base density in the conditional complex measures $\eta_x$. Explicitly, write the projected measure as $d\omega=u\,d|\omega|$ with $|u|=1$ almost everywhere for $|\omega|$. The resulting conditional measures satisfy
\[
 \int F\,d\omega=\int\left(\int F(x,y)\,d\eta_x(y)\right)dm(x)
\]
for every continuous test function $F$. This disintegration is available on these compact metrizable tori. For each $m$ of nonnegative weight the conditional Fourier coefficient is the corresponding coefficient of $f(x,y)$ by Fourier uniqueness in $x$. This includes zero coefficients. Countability gives one full-measure set of $x$ on which all these coefficients are bounded by the same finite conditional variation at $x$. No absolute continuity in $y$ is required.

For each such $x$ the series converges absolutely and locally uniformly near every torus $y=e^{-s\lambda}\theta$, $s>0$, by comparison with $\|\eta_x\|\prod_j(1-|y^{m_j}|)^{-1}$, where $m_j$ run over the finitely many positive generators. Each modulus stays below one on a neighborhood of the deformed torus. The formal identity gives $Vf=U$ there. To rule out hidden analytic cancellation use the same shear and B\'ezout identity from Lemma \ref{initial}. Exclude a base null set so $c(x,y)$ is not identically zero in $y$. If $V(x,y_0)=0$ at an inward point, then $T\mapsto V(x,y_0 T^h)$ has a root at 1 and is not identically zero because its constant coefficient is $Q(X)\ne0$. Choose a small closed disk about 1 avoiding zero and any boundary roots, with image inside the holomorphic neighborhood. For every complex $y$ sufficiently close to $y_0$ a root persists in that disk by Rouch\'e. At that root $U$ also vanishes, forcing $c(x,y)=0$ throughout an open set. This is impossible. The argument works for all $s>0$ at the same good base points.

For arbitrary base $x$, approximate by points $x_n$ in this full-measure set. For fixed $\theta\in\T^k$, the zero-free holomorphic functions $V(x_n,e^{-w\lambda}\theta)$ converge locally uniformly on $\Re w>0$. The limit tends to $Q(X)\ne0$ as real $w\to+\infty$. Hurwitz gives zero-freeness for every base phase. This last extension is needed because a specialized circle may have Haar measure zero on the larger torus.
\end{proof}

\run{Why the denominator must be reduced}
Using rows zero and two instead of zero and one gives $Q^2 f_{q+2}=(PY)^2 f_q$ for every $q\ge0$ in $\Gamma$. Retaining the initial terms gives
\[
 (Q^2-P^2Y^2)f=4P(X)(1+U+Z)(Q+PY).
\]
Cancel $Q+PY$ to obtain
\[
 \boxed{(Q-PY)f=4P(X)(1+U+Z).}
\]
Since $P,Q$ are coprime, $Q-PY$ is primitive and linear in $Y$ and cannot divide the nonzero numerator independent of $Y$. Its initial coefficient is $Q$. The shear may take $Z\mapsto ZT$, $Y\mapsto YT^2$. For $|X|=|Y|=1$ and $s>0$ we have $|P(X)Ye^{-s}|<|Q(X)|$, verifying Lemma~\ref{inward} directly.

\section{The obstruction for a padded sequence}\label{onesec}
\begin{proof}[Proof of Proposition \ref{one}]
We first show that the reduced denominator has positive width. For every integer $j\ge0$, the padded projection formula at $m=j+1$ gives $Q^{j+1}f_j\in\Z[\mathcal G]$. Suppose $Q^j f_j$ were integral. For every sufficiently negative fixed integer $l$, the position represented by $u_i=j\lfloor N_i\rfloor+l$ lies outside its finite support. Indeed these positions are distinct as $l$ varies and all have weight $j$. The coefficient of $Q^j\nu$ there is therefore zero. Recall that the defining measures for $\nu$ are $-\xi_i$. Taking the finite convolution of \eqref{os3} at $u_i$ gives
\[
 (Q^j*r_i)_{u_i}=c_i\alpha_i^{u_i}Q(1/\alpha_i)^j+o(1),
\]
where $r_i$ denotes the zero-extended coefficient row. The left side is integral. The main term on the right has absolute value $|c_i|\alpha_i^{l-3j-j\{N_i\}}$, where braces denote fractional part. Choose $l$ sufficiently negative and then keep it fixed. Since $\alpha_i\to\rho>1$ and $0<c_*\le|c_i|\le c^*$, this absolute value stays in a compact subinterval of $(0,1)$. This is impossible, including when $j=0$. Thus $f_j$ has pole order $j+1$. In particular $f$ has infinite support, so $V$ cannot have width zero.

\subsection*{A one-variable boundary argument}
Use the integer vector $h$ chosen in Lemma \ref{initial}. Write $m_e$ for the last exponent of $V$ in the weight order and $d_h=h\cdot m_e>0$. By construction this exponent also gives the unique highest power of $T$ in $\widetilde V$. We shall show
\begin{equation}\label{endineq}
 |V_{m_e}(x)|<|V_0(x)|\qquad\text{for almost every }x .
\end{equation}
Project $\nu$ onto the torus dual to $\mathcal L$ and disintegrate over base Haar as in Lemma \ref{inward}. Fix a base phase $x$ where the conditional measure has finite variation and all the coefficient identities hold. Write $\eta_x$ for its finite conditional measure on the $y$ torus. Its Fourier coefficients $a_m$ are the coefficients of $f(x,y)$ at all $m$, since negative weights vanish in the padded case. In particular $a_m$ vanishes outside the finitely generated monoid of Section \ref{red}. For $|T|<1$ set
\[
 F_y(T)=\sum_{m:\,a_m\ne0} a_m y^m T^{h\cdot m},\qquad y\in\mathbb T^k .
\]
The series converges absolutely and locally uniformly on compact subdisks, uniformly in $y$, by the geometric-series bound. Hence
\[
 V(x,yT^h)F_y(T)=U(x,yT^h).
\]
Here $yT^h$ denotes the shear of monomials, with the value at zero defined by the polynomial expansion.

For $0<r<1$, convolve $\eta_x$ on the torus with the pushforward of circle Poisson probability of radius $r$ under $e^{it}\mapsto(e^{ih_1t},\ldots,e^{ih_kt})$. The Fourier coefficients of this convolution are $a_m r^{|h\cdot m|}$. Because $h\cdot m\ge0$ on the support, these are the coefficients of $F_y(r)$ as a function of $y$. Fourier uniqueness and absolute convergence give
\[
 \int |F_y(r)|\,dm(y)\le\|\eta_x\|.
\]
Haar invariance gives the same bound for the double integral of $|F_y(re^{it})|$ over $y$ and $t$. Fatou along any fixed sequence $r\uparrow1$ shows that for almost every $y$ the boundary quotient is integrable in $t$, ignoring its finitely many candidate poles.

Exclude the null set where the last coefficient vanishes or the B\'ezout constant $c(x,y)$ vanishes. This is legitimate for almost all $x$ and then almost all $y$, because both are nonzero Laurent polynomials. The polynomial $V(x,yT^h)$ in $T$ has no root in the open disk by the holomorphic identity and B\'ezout. A root on the unit circle would be an uncancelled pole of the rational quotient and violate boundary integrability. Thus all $d_h$ roots have modulus strictly greater than one. Their product in modulus is
\[
 \frac{|V_0(x)|}{|V_{m_e}(x)y^{m_e}|}
 =\frac{|V_0(x)|}{|V_{m_e}(x)|}>1 .
\]

This proves \eqref{endineq}. The vanishing of the negative weights was essential in the Poisson estimate. For example, the point mass at $1$ has every circle moment equal to one, but the series of its nonnegative coefficients is $1/(1-T)$, whose boundary modulus is not integrable.

By \eqref{endineq} and Parseval the last Laurent coefficient has squared coefficient norm strictly less than $\int|Q|^2=3$. It is therefore a signed monomial or a sum of two distinct signed monomials. A monomial fails where $|Q|<1$, for example near $X=e^{4\pi i/5}$. For a binomial the nonnegative continuous difference $|Q|^2-|V_{m_e}|^2$ has mean one and a nonconstant Fourier coefficient of modulus one. Indeed $|Q|^2$ has three nonzero positive frequencies and a binomial square at most one pair of opposite frequencies. Equality in the integral triangle inequality is impossible for a nonzero continuous density against a nonconstant character on a torus. This contradiction proves the proposition.
\end{proof}

\subsection{A lower bound for the growing amplitude}
The obstruction just proved applies when actual zeros precede the origin. We now produce those zeros from a hypothetical small amplitude. In this argument the indices $k_i$ are chosen afresh inside a gap.

\begin{lemma}\label{amp}
For each $B>0$ there are $K_B,\epsilon_B>0$ with the following property. Let $1<\alpha<\rho$ and $\rho-\alpha<\epsilon_B$. Suppose
\[
 a_j=C\alpha^j+\widehat\lambda(j)\in\Z\quad(j\ge0),
 \qquad C\in\R\setminus\{0\},\qquad \|\lambda\|\le B .
\]
Then $|C|\ge\alpha^{-K_B N(\alpha)}$. No algebraicity hypothesis on $\alpha$ is required.
\end{lemma}
\begin{proof}
If the assertion fails, take counterexamples with exponent $i$ and neighborhood radius $1/i$. With $H_i=\lfloor-\log|C_i|/t_i\rfloor$ we have $H_i/N_i\to\infty$. On each compact scaled subinterval of $(1/5,4/5)$ at scale $H_i$ the growing term is uniformly negligible. Apply Lemma~\ref{filter} on $[1/3,2/3]$. On a subsequence we obtain products $J_i$ of a fixed number $r$ of differences with $\deg J_i=o(H_i)$. All indices needed in the middle third are nonnegative. We have
\[
 (1-1/\alpha_i)^r\le J_i(1/\alpha_i)\le1,\qquad
 \|J_i\|_1\le2^r .
\]
Thus $C_i'=C_iJ_i(1/\alpha_i)\ne0$ and $H_i'=\lfloor-\log|C_i'|/t_i\rfloor=H_i+O(1)$. By integrality the filtered row $J_i*a_i$ has boundedly many nonzero entries in the middle third. Take an integer $k_i$ nearest the midpoint of a zero interval there of length $\gg H_i$.

\begin{figure}[htbp]
\centering\includegraphics[width=.99\linewidth]{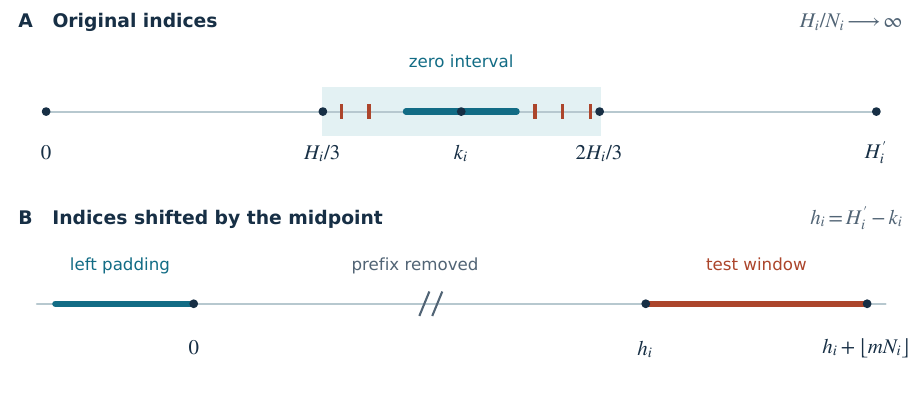}
\caption{The two scales in the proof of Lemma~\ref{amp}. The ticks mark exceptional positions after differencing in the middle third. Centering in a long gap gives left padding. The lower panel enlarges the final window of length $\lfloor mN_i\rfloor$, omitting part of the prefix. Neither panel is to scale.}\label{fig:scales}
\end{figure}
Since $H_i/N_i\to\infty$, the gap in Figure~\ref{fig:scales} supplies room for every fixed multiple of $N_i$.

Let $F_i$ be the Taylor series of the filtered row starting at $k_i$, extended by zero at negative indices. Put $h_i=H_i'-k_i\asymp H_i$. Write $[a_i,b_i^*]$ for the integer zero interval chosen in the middle third and put $\ell_i=k_i-a_i$. Since $k_i$ is nearest its midpoint, $\ell_i\asymp H_i$. The preceding $\ell_i$ entries vanish and
\[
 k_i-\ell_i=a_i\ge H_i/3-1>\deg J_i
\]
eventually. Thus for every $j\ge-\ell_i$ we have
\[
[z^j]F_i=C_i'\alpha_i^{k_i+j}+\widehat\lambda_i'(j),
\]
where $d\lambda_i'(z)=z^{k_i}J_i(1/z)\,d\lambda_i(z)$ has variation at most $2^rB$.

Fix an integer $m\ge0$ and put $b_i=h_i+\lfloor mN_i\rfloor-1$. For $-\ell_i+3m\le j\le b_i$ all the shifted indices are still covered, giving
\[
 [z^j](Q^mF_i)
 =C_i'\alpha_i^{k_i+j}Q(1/\alpha_i)^m
 +\int_{\T} z^j Q(1/z)^m\,d\lambda_i'(z).
\]
The measure in the integral has variation $O_m(1)$. Since $|C_i'|\alpha_i^{H_i'}\le1$, the absolute value of the first term is at most
\[
 \alpha_i^{j-h_i-m(N_i+3)}\le\alpha_i^{-(b_i-j)}.
\]
This is a uniform exponential bound in the distance to the right endpoint since $\alpha_i\to\rho>1$. The coefficients vanish throughout the remaining left padding. For fixed $m$, both $\ell_i-3m$ and $b_i$ are comparable to $H_i$ because $H_i/N_i\to\infty$. Lemma~\ref{pad} therefore gives
\[
 \big\|[Q^m F_i]_{<h_i+\lfloor mN_i\rfloor}\big\|_1=O_m(1).
\]
At $m=0$ this bounds the absolute coefficient sum of $C_{0,i}=[F_i]_{<h_i}$. Put $R_i=z^{-h_i}(F_i-C_{0,i})$. For $m\ge1$ subtracting $Q^mC_{0,i}$ costs at most $3^m\|C_{0,i}\|_1$. Shifting the resulting series back by $h_i$ proves \eqref{os2}.

The identity for $F_i$ before convolution by $Q^m$, restricted to $j\ge h_i$, gives \eqref{os1} with $c_i^{\rm new}=C_i'\alpha_i^{H_i'}$, whose modulus lies between $1/\alpha_i$ and one.

The signed correction is
\[
d\xi_i=-z^{h_i}d\lambda'_i+z^{h_i}C_{0,i}(1/z)\,dm.
\]
Its variation is at most $\|\lambda_i'\|+\|C_{0,i}\|_1=O(1)$. For $h_i+l\ge-\ell_i$ its $l$th moment is
\begin{align*}
 -\widehat{\lambda_i'}(h_i+l)+[z^{h_i+l}]C_{0,i}
 &=C_i'\alpha_i^{H_i'+l}-[z^{h_i+l}]F_i+[z^{h_i+l}]C_{0,i}\\
 &=C_i'\alpha_i^{H_i'+l}-[z^l]R_i .
\end{align*}

Since $h_i/N_i\to\infty$, the identity holds throughout $|l|\le MN_i$ eventually for each fixed $M>0$. This proves \eqref{os3} with zero error, contradicting Proposition~\ref{one}.
\end{proof}
\begin{cor}\label{alternative}
Fix $B,L>0$. For all $B$-tame $\alpha$ sufficiently close to $\rho$ from below, the following alternative holds simultaneously for every nonzero $W\in\Z[z]$ of degree $d_W$ and length at most $L$. With $A$ from \eqref{tame},
\[
 W(1/\alpha)=0\quad\text{or}\quad
 |W(1/\alpha)|\ge |A|^{-1}\alpha^{-d_W-K_{BL}N}
 \ge B^{-1}\alpha^{-d_W-K_{BL}N}.
\]
\end{cor}
\begin{proof}
Write $W=\sum_{l=0}^{d_W} w_l z^l$. Apply the filter directly to the original tame row, delaying by its degree. For $j\ge0$,
\[
 \sum_{l=0}^{d_W}w_l b_{j+d_W-l}
 = A\alpha^{d_W}W(1/\alpha)\alpha^j
 +\int_{\T} z^j z^{d_W} W(1/z)\,d\mu(z).
\]
The least input index is $j$ and the measure has variation at most $BL$. If the growing coefficient is nonzero, Lemma~\ref{amp} applies with this cap, independently of $d_W$.
\end{proof}

\section{Specialization and exact divisibility}\label{forward}
Return to the tame case. In the finite lattice of Section \ref{red}, choose integer sequence representatives for one basis once and for all, using the constant sequence for its first element. Let $W_i(z)$ be the specialization of the reduced $V$. Its initial part is $Q(z)$ and the remaining exponents have strictly positive limiting weights. Eventually $W_i$ is a polynomial with constant coefficient one, $\deg W_i=O(N_i)$ and $\|W_i\|_1\le\|V\|_1$.

The choice of representatives fixes the entire sequence $(W_i)$. For any one truncation we need only finitely many further relations between its positions and these representatives. Each holds eventually on the sequence already chosen in Section~\ref{expand}. Increasing the accuracy can increase the threshold on $i$ without changing the representatives or requiring another extraction.

\begin{lemma}\label{suppression}
For every fixed $A>0$ the same polynomials satisfy
\[
 |W_i(1/\alpha_i)|\le \alpha_i^{-A N_i}
\]
for all sufficiently large $i$.
\end{lemma}
\begin{proof}
Choose $p>A+1$ larger by at least one than every weight in $U,V$. Take an integer $m>p+5$ and an admissible cutoff $r\in(p+2,p+3)$ in \eqref{cut}. Set $B_r=\sum_{0\le q<r} Q^m f_q$. By $Vf=U$, the finite difference $VB_r-Q^mU$ has no term of weight below $r$. Since $V$ has nonnegative weights, specialization and \eqref{cut} give
\[
 Q^m(W_i R_{m,i}-L_{m,i}U_i)\equiv 0
 \quad\text{through }\lfloor pN_i\rfloor .
\]
The margin $r-p$ absorbs all $o(N_i)$ offsets. The series in parentheses is bounded below in exponent, so $Q(0)=1$ allows cancellation by its least coefficient. At $j=\lfloor pN_i\rfloor$ the polynomial $L_{m,i}U_i$ has ended and every argument of $R_{m,i}$ in the convolution is positive by a fixed proportion of $N_i$. Thus \eqref{grow} gives
\[
 0=c_iL_{m,i}(1/\alpha_i)\alpha_i^j W_i(1/\alpha_i)+O_{m,V}(1).
\]
The two prefactors are bounded away from zero. The test parameters $p,m,r$, temporary filter and threshold on $i$ may depend on $A$. The polynomial $V$ and all its representatives are unchanged.
\end{proof}

\begin{lemma}\label{exact}
Eventually $W_i(1/\alpha_i)=0$.
\end{lemma}
\begin{proof}
Choose fixed $L,R>0$ on the extracted subsequence so that $\|W_i\|_1\le L$ and $\deg W_i\le R N_i$. With these two bounds fixed, choose $T>R+K_{BL}$. Lemma~\ref{suppression} gives $|W_i(1/\alpha_i)|\le\alpha_i^{-T N_i}$ eventually. Since $\alpha_i^{(T-R-K_{BL})N_i}\to\infty$, this contradicts the nonzero alternative in Corollary~\ref{alternative}. The length and degree bounds do not change when the accuracy $T$ is chosen.

\end{proof}

\subsection{Counting the interior roots}
\begin{proof}[Proof of Theorem \ref{bil}]
By reciprocity and minimality $S_i\mid W_i$. It remains to show that the quotient has no other roots off the circle. For a vector $r$ of logarithmic radii, the corresponding torus consists of points with coordinate moduli $\exp(r_j)$.

Let $l_i$ be the specialized exponent vector of the basis, with first entry 1. Then $l_i/N_i\to\omega=(0,\lambda)$. Let $E$ be the component of the log-radii with no zero at any phase containing $-s\omega$ for $s>0$. It contains the ray by Lemma \ref{inward}. It is open by compactness and convex by the following argument. For each integer multi-index $j$, the Laurent coefficient $a_j$ of $1/V$ computed by contour integration is locally constant as a function of the log-radius by contour deformation in small boxes. Hence it is constant throughout the component. For a closed box of radius $\epsilon$ about $r$ in the component, the estimate at the corner $r+\epsilon\operatorname{sgn}(j)$ gives $|a_j|e^{j\cdot r}\le C_r e^{-\epsilon\|j\|_1}$. The Laurent expansion therefore converges absolutely there at radius $r$. H\"older gives absolute convergence on segments between any two such radii, and the finite convolution with $V$ still gives 1. Thus the segment is zero-free.

Eventually $r_i=-l_i/N_i\in E$. Since $0\in\overline E$, every $u r_i$ for $0<u\le1$ lies in $E$. Indeed choose $q\in E$ close enough to zero that $r_i-(1-u)q/u\in E$ and take the convex combination. This works with just one threshold on $i$, however small $u$ is. It proves
\[
 W_i(z)\ne0\quad(e^{-1/N_i}\le |z|<1).
\]
On the inner boundary deform the log-radius from $r_i$ to $-s\omega$ in $E$ keeping the phases $e^{it l_i}$ fixed. For large $s$ the loop differs from $Q(e^{it})$ by at most $\sum_{m\ne0}\|V_m\|_1 e^{-s\lambda\cdot m}<\min_{|X|=1}|Q(X)|$. Its winding is one since the roots of $Q$ have moduli $1/\rho,\sqrt\rho,\sqrt\rho$. The argument principle and the annulus give exactly one interior zero, with multiplicity.

That zero is $1/\alpha_i$ by Lemma \ref{exact}. The quotient $C_i=W_i/S_i$ is integral with constant term 1. If nonconstant its root moduli are all at least 1 and their product is $1/|\operatorname{lc}(C_i)|\le1$. Thus all are 1 and the leading coefficient is a unit. Taking positive powers of the roots gives multisets with monic integral polynomials of bounded coefficients at this fixed degree by symmetric functions. Each root therefore has finite power orbit. This proves cyclotomicity up to sign with repetitions allowed. No estimate depending on that degree is used to select the filter.

Changing the overall sign if necessary gives the required product. If no uniform $K_B,\eta_B$ existed, for every $i$ we could choose an input within $1/i$ of $\rho$ having no product meeting both bounds with $K_B=i$. The construction yields a subsequence with both bounds for one finite constant, a contradiction.
\end{proof}

\run{Specializing the same denominator}
Substitute $(X,U,Z,Y)=(z,z^s,z^t,z^n)$ in the reduced pair. The denominator is exactly $W_n=Q-z^nP$ and the numerator is $4P(z)(1+z^s+z^t)$. Both extra shifts survive in the numerator alone. Here $W_n(1/\alpha_n)=0$ from the outset, so the first alternative of Corollary~\ref{alternative} holds.

At $n=64$ we have $(s,t)=(8,26)$. The weight-one origins become $64$ and $72$, and direct factorization gives
\[
 -W_{64}=\Phi_1\Phi_3\Phi_{12}S_{60},
\]
where $\Phi_j$ denotes the $j$th cyclotomic polynomial and $S_{60}$ the minimal Salem factor of degree $60$. The cancelled factor would have specialized to $Q+z^{64}P$. It is negative at $\rho$ and eventually positive on the real axis, so retaining it would introduce another exterior root.

For a direct check of the cyclotomic part, at a primitive root $z$ of order $b$ apply the automorphism $z\mapsto cz^j$ with $(j,c)=(2,1),(2,-1),(1,-1)$ according as $b$ is odd, twice odd or divisible by four. Eliminating $z^{64}$ gives
\[
 (P(cz^j)Q(z)^j)^2-(Q(cz^j)P(z)^j)^2=0.
\]
Denote the left side by $A_{j,c}$ and put $A=A_{2,1}A_{2,-1}A_{1,-1}$. Thus the product of the distinct cyclotomic factors of $W_{64}$ divides both $W_{64}$ and $A$ in $\Z[z]$. Set
\[
 C=(z^3-1)(z^4-z^2+1)=\Phi_1\Phi_3\Phi_{12}.
\]
Direct division gives $W_{64}\bmod C=0$ over $\Z$. For the reverse bound, the monic gcd over $\mathbb F_5$ is
\[
 \gcd(\overline W_{64},\overline A)
 =z^7-z^5-z^4+z^3+z^2-1=\overline C.
\]
One can check this by starting with $(f,g)=(\overline W_{64},\overline A)$ and replacing $(f,g)$ by $(g,f\bmod g)$ until $g=0$, then making $f$ monic. The product of the distinct cyclotomic factors is monic, so reduction preserves its degree. This bounds that degree by seven, proving that the product is $C$. The phase argument at the start of the example applies at $64$ since $|\phi'|\le3+2(2/(1-0.87)+1/(\rho-1))<64$ by the logarithmic derivative of $P$. Thus the circle roots are simple and no further multiplicities occur.

\begin{cor}\label{global}
On a uniformly tame family below $\rho$, both $\kappa$ and $D/N$ are bounded. This applies in particular when $\sigma_*$ is bounded.
\end{cor}
\begin{proof}
Fix a tameness bound $B$ and take the neighborhood supplied by Theorem~\ref{bil}. An infinite sequence of distinct inputs outside it would have a subsequence converging in $[1,\rho-\eta_B]$. Use \eqref{tame} as a representation \eqref{row} on $j\ge0$ with $e=0$ and cost at most $2B$. Proposition~\ref{acc} makes the limit Pisot, contradicting Siegel's minimum. On the finite complement use $C=1$ and enlarge the bounds, since $N(\alpha)>0$. Inside the neighborhood use Theorem~\ref{bil} and the fact that each nonzero integral coefficient contributes at least one to the absolute coefficient sum.

If $\sigma_*(g)\le B$, choose an admissible pair with $M_{gc}(h)\le B+1$. Interpolation gives a row of cost at most $2(B+1)$ independently of the auxiliary degree. Poisson absorption then gives $2(B+1)$-tameness. This argument requires neither attainment of the infimum nor a uniform lower bound on the nonzero exterior residue.
\end{proof}

\section{Sparse products and a two-variable polynomial}\label{sparse}
We begin the proof that bounded $\kappa$ implies bounded $\tau$, independently of the moment argument. A fiber in one variable is the polynomial obtained by fixing the other variables. A torsion point of a torus is a point all of whose coordinates are roots of unity. A Laurent unit over $\Z$ is a signed monomial. We use Kronecker's observation that a monic integral polynomial with nonzero constant and all roots in the closed unit disk has only roots of unity. Indeed the multisets of positive powers of its roots yield integral polynomials of the same degree with bounded coefficients, so each root has finite power orbit.

\begin{prop}[Coefficient-preserving extraction]\label{core}
Fix a positive integer $s$ and let $S_i$ be distinct minimal Salem polynomials below $\rho$. For each $i$ choose any cyclotomic product $C_i$ for which $D_i=S_iC_i$ has at most $s$ terms. On a subsequence $\alpha_i\to\rho$ and there is a fixed integral Laurent polynomial
\[
 F(X,Y,\mathbf T)=H(X,Y)J(X,Y,\mathbf T),\qquad m(J)=0,
\]
where $H$ is eligible in the sense of \eqref{formH}. The tuple $\mathbf T$ may be empty. There are integers $n_i\to+\infty$ and integer vectors $\mathbf v_i$ such that
\[
 F(z,z^{n_i},z^{\mathbf v_i})=D_i(z)
 \quad\text{up to a Laurent unit}.
\]
Here $z^{\mathbf v_i}$ denotes the tuple of monomials. The terms of $F$ specialize without collisions, preserving their coefficients up to a common sign. In fact any fixed finite set of distinct exponent vectors separates under all sufficiently late evaluations. The factor $H(z,z^{n_i})$ contains $S_i$ exactly once and is otherwise cyclotomic up to a Laurent unit.
\end{prop}

The two parts of this conclusion serve different purposes. The factor $H$ controls the roots and the interlacer. We retain the full product $F$ because a bound on the number of terms in a product need not pass to its factors.

\subsection{Separating exponents}

The orders and total degree of $C_i$ need not be bounded even at fixed sparsity. Indeed multiplying a fixed witness by $(z^M-1)^a$ with $M$ exceeding its degree multiplies the support size by $a+1$ and allows arbitrarily large torsion orders. The multiplicity at a single nonzero root of a polynomial with $s$ terms is at most $s-1$, by the Vandermonde matrix from the operators $(z\,d/dz)^j$ for $0\le j<s$. This does not bound the total number of roots.

Recall that $m(F)$ denotes the integral of $\log|F|$ on the unit torus. Here $m(D_i)=\log\alpha_i$ by Jensen's formula.
\begin{lemma}\label{tail}
For fixed $s$ the negative tails of the logarithms of trigonometric polynomials on a connected torus having at most $s$ distinct terms and some coefficient of modulus at least one are uniformly integrable.
\end{lemma}
\begin{proof}
For at most $s$ distinct characters on a connected torus with one coefficient of modulus at least 1, the measure $\mu$ where the sum has modulus below $\epsilon$ satisfies $\mu\le C_s\epsilon^{c_s}$ with $c_s>0$. Start with a monomial. In the induction choose another character to eliminate by differencing a translate against a unimodular multiple of the original. The mean overlap of the small set with its translate is $\mu^2$. Shifts where the distinguished coefficient is multiplied by a factor of modulus below $\mu^2/4$ have measure at most $\mu^2/4$ by circle Haar for the nontrivial character ratio. If $\mu>0$ some remaining shift has overlap at least $\mu^2/2$. After scaling, induction gives $\mu^2/2\le C_{s-1}(8\epsilon/\mu^2)^{c_{s-1}}$. This proves the claim with enlarged constants, including thresholds above one. For $X=\log^-|F|=\max(0,-\log|F|)$ we obtain by integration
\[
 \int(X-L)_+\le C_s e^{-c_sL}/c_s,\qquad
 \int_{X>L} X\le C_s(L+1/c_s)e^{-c_sL}.
\]
The first bound controls truncation and the second proves uniform integrability.
\end{proof}

\begin{lemma}[Rigidity on the circle]\label{rigid}
Let $A\in\Z[X^{\pm1}]$ be nonzero. If $|A|\le|P|$ on the unit circle, then $A$ is a signed monomial times $P$ or $Q$.
\end{lemma}
\begin{proof}
By Parseval, $\|A\|_2^2\le3$. A single signed monomial fails at $X=e^{4\pi i/5}$, where $|P|<1$. If $\|A\|_2^2=2$, then $A$ is a signed binomial. The continuous nonnegative function $|P|^2-|A|^2$ has mean one. Every nonconstant Fourier coefficient is an integer of modulus strictly less than one by the strict integral triangle inequality, hence zero. This is impossible since $|P|^2$ has three nonzero positive frequencies and $|A|^2$ at most one. If $\|A\|_2^2=3$ the inequality is equality everywhere. Factoring $A(X)A(1/X)=P(X)P(1/X)$ in the Laurent ring gives the claim since $P$ and $Q$ are irreducible and nonassociate.
\end{proof}

\begin{lemma}[One moving direction]\label{direction}
Let $t$ denote a tuple of Laurent variables. Suppose the integral Laurent polynomial
\[
 J=P(X)Z^m+\sum_{j=1}^m\sum_a A_{j,a}(X)t^a Z^{m-j}
\]
is irreducible, $m>0$, and its constant term in $Z$ is a single $t$-monomial times $\pm X^u Q(X)$. Suppose that all roots in $Z$ have modulus one whenever $X,t$ have unit coordinates. Then the ratios $a/j$ for nonzero $A_{j,a}$ are all equal.
\end{lemma}
\begin{proof}
Each slope $a/j$ is a vector. Collect the finitely many distinct slopes. If there is more than one, choose a vertex of their convex hull different from the bottom slope at $j=m$. Choose an integral linear functional $h$ with a unique maximum at that vertex, by rational approximation, and scale it so that $L=\max h\cdot a/j$ is integral. Put
\[
 J_u(V)=u^{mL}J(X,su^{-h},u^{-L}V)
 = P(X)V^m+\sum_{j,a}A_{j,a}(X)s^a u^{jL-h\cdot a}V^{m-j}.
\]
All exponents of $u$ are nonnegative even when $L<0$. At $u=0$ we get $V^{m-k}E(V)$, where $0<k<m$ is the largest index with maximizing slope. The degree of $E$ is $k$, its leading coefficient is $P(X)$, and its constant coefficient is $A_{k,a}(X)s^a$ for a single $a$.

Fix $X,s$ with all coordinates on the unit circle. Each positive power sum of the $V$ roots is holomorphic in $u$ by Newton's identities and bounded by $m$ on $|u|=1$. The same bound holds inside the disk. A root $\xi$ of modulus greater than one would give a pole at $1/\xi$ in the generating function $\sum_{\xi}\xi z/(1-\xi z)$ of these sums, since equal roots contribute with the same multiplicity sign. Thus every root stays in the closed disk. Taking the product for $E$ gives $|A_{k,a}(X)|\le |P(X)|$. Lemma \ref{rigid} forces equality for every unit $X$, so all the roots of $E$ lie on the unit circle.

Around each distinct root $\xi$ of $E$ of multiplicity $j$ take a small contour isolating its cluster from the other roots and from zero. The sum of the roots inside is holomorphic near $u=0$ by integration of $VJ'_u(V)/J_u(V)$ in $V$. Its modulus is at most $j$, with equality at zero where it is $j\xi$. By the maximum principle and equality in the triangle inequality, all the roots in the cluster stay equal to $\xi$. Hence $E$ divides $J_u$ for $u$ near zero at these parameters.

Divide in $V$ over $\Q(X,s)[u]$. The remainder has coefficients polynomial in $u$ with denominators powers of $P(X)$. For every such $X,s$ they vanish near zero, hence also at $u=1$. Clearing denominators and using Fourier uniqueness in $X,s$ shows $E\mid J_1$ over $\Q(X,s)$. Both factors have positive degree and nonzero constant term in that field. The polynomial $J$ is primitive in $Z$ by irreducibility, so Gauss's lemma gives a nontrivial Laurent factorization. This contradiction proves the lemma.
\end{proof}

Irreducibility in Lemma~\ref{direction} is essential. The product
\[
 (PZ-Q)(Z-t)=PZ^2-(Pt+Q)Z+Qt
\]
has both roots on the circle when $|X|=|t|=1$. Its slopes are $0,1,1/2$, although each factor uses just one direction.

\begin{lemma}[Specializing a factor of measure one]\label{zeroJ}
Let $J$ be an integral Laurent polynomial with $m(J)=0$. Every nonzero specialization obtained by substituting integer powers of a single variable has all its nonzero roots on the unit circle. If its terms specialize without collisions and the evaluation vector is primitive, the specialization is a cyclotomic product up to a Laurent unit.
\end{lemma}
\begin{proof}
Substitute powers $z^{b_j}$ for its variables. If all $b_j$ vanish the statement is immediate. Otherwise divide the exponent vector by its common divisor and complete the resulting primitive linear functional to an integral change of coordinates. It suffices to specialize all transverse variables to one, since replacing $z$ by a positive power preserves the unit circle and its complement. For positive width, Jensen in that coordinate gives
\[
 0=m(J)\ge m(J_{\rm top})\ge0.
\]
The second inequality follows by iterating Jensen down to a nonzero integer. Apply the same argument from the opposite end. Almost every transverse fiber has all nonzero roots on the circle. Approach the desired fiber by these fibers and use Hurwitz on the two open regions $0<|z|<1$ and $|z|>1$. This holds even if both extreme coefficients degenerate, provided the specialized polynomial is nonzero. Width zero gives a monomial.

For the last assertion use the evaluation vector as the first row of a unimodular transformation. Separation makes the highest coefficient in that coordinate a single transverse monomial times a nonzero integer $b$. Jensen gives $0=m(J)\ge\log|b|$, so $|b|=1$. The same argument works at the other end. Normalize by a signed monomial and apply Kronecker's theorem.
\end{proof}

Without separation the scalar may change. For instance $1+X$ specializes at $X=1$ to $2$. When a specialization divides a monic polynomial with unit constant coefficient, its scalar is a unit by divisibility.
\begin{proof}[Proof of Proposition \ref{core}]
Apply Lemma \ref{tail} to $D_i$ divided by its largest coefficient in modulus. The logarithm of this largest modulus is at most $m(D_i)+O_s(1)$, so integrality leaves finitely many coefficient lists.

Pass to fixed coefficients and $\alpha_i\to b\in[1,\rho]$. Include the constant exponent 1 with the finitely many exponent sequences. Diagonalize all integer combinations to eventual constancy or divergence to a signed infinity. The subgroup of integral relations that eventually vanish is saturated, since vanishing of a nonzero integer multiple forces vanishing of the underlying sequence. It is finitely generated, so late integer evaluations descend simultaneously to the free abelian quotient. Its element 1 is primitive by evaluation. Split off that basis element as $X$, with remaining variables $Y$. For each original term, write its exponent class in this basis and retain its coefficient. The resulting integral Laurent polynomial $F(X,Y)$ specializes exactly to $D_i$ by substituting $X=z$ and $Y_j=z^{u_{j,i}}$, where the $u_{j,i}$ are the basis representatives. We call $Y$ the moving variables. Nontrivial characters average to zero eventually, so the pushed circle measures converge weakly to full Haar. Truncate the logarithm below and use the uniform tail estimate. Thus $m(F)=\log b$.

A block collects the terms with the same moving monomial, that is, the same powers of the $Y$ variables. Different blocks have gaps in their specialized exponents tending to infinity since a bounded gap would give a constant relation. Some moving variable is necessary by distinctness and bounded coefficients. Choose a primitive integral slicing direction on moving exponents ordering these finitely many blocks as in all sufficiently late specialized evaluations. One late evaluation divided by its gcd works. Make it the exponent of $Z$ by an integral change of basis, writing other moving variables as $t$. The two extreme coefficients are single transverse monomials times polynomials in $X$. Each $D_i$ is reciprocal up to sign. Reflect the finite exponent list in its largest exponent by sending $j$ to $\deg D_i-j$. Every reflected position has a partner in the list. Since all equality relations stabilize, the partner is eventually fixed for each term. The top and bottom blocks therefore reverse one another up to translation and sign. The bottom coefficient is the reversal of the top polynomial $A$ up to a Laurent unit. Normalize $A$ monic with nonzero constant.

Outside the unit circle, dividing out the top moving power gives local uniform convergence to $A$ up to a fixed Laurent unit. By Rouch\'e and the single exterior root, $A$ has exactly one simple exterior zero $b$ if $b>1$ and none if $b=1$. For existence at $b>1$ use convergence at the moving zeros on a compact neighborhood. Thus $m(A)=\log b=m(F)$.

For each fixed choice $(X,t)$ of unit parameters, denote the roots in $Z$ by $\zeta_l(X,t)$, with multiplicity, wherever the top coefficient is nonzero. Jensen in $Z$ gives
\[
 \int\sum_l\log^+|\zeta_l(X,t)|\,dm(X,t)=m(F)-m(A)=0,
\]
where $\log^+u=\max(0,\log u)$. Off the exceptional finite set $A(X)=0$ on the circle, degree is constant and having a root of modulus greater than one is an open condition. All roots are therefore in the closed disk for every unit parameter there. Equal end moduli force every root onto the circle. At slice distance $j$ from the top of degree $m$, each separate transverse coefficient has modulus at most $\binom mj|A(X)|$ by symmetric functions and Fourier extraction. Hence each circle zero of $A$ divides all coefficients with full multiplicity by Taylor expansion along an arc. Rationality and Gauss's lemma extend this to the corresponding integral irreducible factors.

If $b>1$ the factor of $A$ containing $b$ cannot have a circle zero. Otherwise it divides $F$ and every late specialization has the same exterior zero, contrary to distinctness. All other factors are cyclotomic by Kronecker. Thus $b$ is Pisot and equals $\rho$ by Siegel's least Pisot theorem. After stripping the stationary cyclotomic factors, the extremes are $P$ and a signed monomial times $Q$. The circle property extends by continuity. The case $b=1$ is excluded next.

\subsection*{The factor carrying the exterior root}
If $b=1$, apply Lemma~\ref{zeroJ} to $F$ itself, contradicting $S_i\mid D_i$. Otherwise factor the stripped lift integrally. Top coefficients multiply to $P$ times a unit, so one irreducible factor carries $P$. That factor has logarithmic measure at least $\log\rho$ by Jensen. Every other factor has measure zero on the logarithmic scale by additivity and nonnegativity. Its specialization is nonzero since $D_i\ne0$, and monicity and the unit constant of $D_i$ pass to its Laurent divisors up to sign and shift. These factors therefore contribute only cyclotomic roots. This avoids classifying their supports.

The unique factor carrying $P$ has bottom a unit times $Q$. Indeed the other factors have unit leading coefficients and all fiber roots on the circle, hence their bottom coefficients have modulus one on the torus and are units by Parseval. A factor independent of $Z$ divides both ends and is a unit since $P,Q$ are coprime. We have used irreducibility only in the Laurent ring.

\subsection*{Extracting the moving exponent}
After a monomial normalization the factor carrying $P$ satisfies Lemma \ref{direction}, since its leading coefficient does not vanish for $|X|=1$ and its roots belong to the corresponding fibers of the product. Thus the differences of its moving exponents lie on one rational line. Let $a$ be the primitive lattice vector on this line oriented toward the top. Returning to the moving variables $Y$, we can write the factor as a Laurent unit times $H(X,Y^a)$, with
\[
 H=P Y^r+\sum_{j=1}^r B_j(X)Y^{r-j},\qquad B_r=\pm X^u Q.
\]
The variable in the second slot of $H$ is now a single indeterminate. The assertion about roots on the unit circle follows since the map $Z\mapsto Y^a$ at fixed unit transverse parameters is a nonzero power map times a unit scalar. The irreducibility of $H$ follows from that of the factor, as a nontrivial factorization remains nontrivial under the primitive monomial substitution.

We check that the specialization of $Y^a$ is $z^{n_i}$ with $n_i\to+\infty$. In a given direction, the extremal part of a product is the product of the extremal parts, working over $\Q(X)$ in the moving variables. If the product is a single monomial, each extremal part must itself be a monomial since the only Laurent units over a field are scalar monomials. The chosen slicing direction and every late evaluation direction have the same unique top and bottom moving exponents of the full product. In either direction maxima add. The sum of the chosen top exponents attains the maximum for every late evaluation, so each individual top exponent must still maximize there. The same holds at the bottom. In the factor carrying $P$ their difference is $r a$, so the evaluation of $a$ is positive. It cannot stay bounded by stabilization, since a nonzero moving vector cannot represent a constant exponent. This proves the assertion.

Complete $a$ to a basis of the moving lattice and denote its monomial by $Y$ in the new coordinates. The other coordinates give $\mathbf T$. The change is unimodular, so the coefficient list of the full lift is preserved. Distinct original positions gave distinct classes in the free quotient. Any fixed nonzero difference of lattice exponents has eventually nonzero evaluation by construction, and this property survives the change of basis. Thus the full lift separates as claimed. Restore every stationary cyclotomic factor and every other factor set aside above, absorbing the normalizing units into their product $J$. Additivity of $m$ gives $m(J)=0$. Since the other factors specialize to cyclotomic products up to units, $H(z,z^{n_i})$ contains the Salem factor exactly once.
\end{proof}

\section{All large specializations of a fixed polynomial}\label{special}
Here we start with any eligible $H$ as in \eqref{formH}. We impose no prior assumption that a Salem specialization exists. We write $S_n$, $C_b$ and $L$ for $S_{H,n}$, $C_{H,b}$ and $L_H$ throughout this section.

\begin{theorem}\label{allspec}
For all sufficiently large integers $n$,
\[
 F_n(z)=z^{-u}H(z,z^n)= S_n(z)C_{n\bmod L}(z),
\]
where $S_n$ is a single minimal Salem polynomial occurring once, $L$
is fixed and the $C_b$ are fixed monic cyclotomic products.
If $\alpha_n$ is the Salem root, then
\[
 \alpha_n-\rho\sim-\frac{B_k(\rho)}{P'(\rho)}\rho^{-kn},
 \qquad \deg S_n=rn+3-u-\deg C_{n\bmod L}.
\]
In particular any infinite subsequence with Salem roots below $\rho$
forces $B_k(\rho)>0$, and the entire tail then increases strictly to $\rho$.
\end{theorem}
\begin{proof}
For large $n$ the extreme blocks are separated, so $F_n$ is monic
of degree $d_n=rn+3-u$ with constant coefficient $\epsilon$.

\smallskip\noindent\textit{Circle count.}
Locally in $t$ the roots of $H(e^{it},Y)$ have real analytic arguments $\phi_a(t)$,
counted with multiplicities. Here are details at a collision. Isolate a
cluster by a contour and map its arc of the circle to the real line by a
fixed fractional linear transformation with pole away from the cluster.
Contour integration of power sums gives analytic elementary symmetric
coefficients. Center the real roots at their mean. If the sum of their
squares vanishes identically, the cluster coincides. Otherwise, at a
collision of the whole cluster this sum has even order $2l$ and positive
leading coefficient. All centered roots are $O(|t-t_0|^l)$. Dividing
them by $(t-t_0)^l$ leaves analytic elementary symmetric coefficients
by removable divisibility. At the center the scaled roots are real by
continuity, have sum zero and positive sum of squares, and so split
into smaller clusters. Induct on the cluster size and undo the scaling.
A finite cover gives a common bound $M$ on the absolute phase derivatives.

For $n>M$ each phase difference $nt-\phi_a(t)$ increases strictly.
Choose a starting point and a finite partition of a full turn into
phase charts, with all endpoints away from zeros of $F_n$. On each chart
the crossing count is the increment of
\[
 \sum_a\left\lfloor(nt-\phi_a(t))/(2\pi)\right\rfloor .
\]
The sum of the fractional parts has the same value on either side of
each chart boundary, and at the two ends of the full turn, by equality
of the multisets modulo $2\pi$. Thus the total count is $rn$ minus
the winding of the product of the fiber roots. This product is
$(-1)^r\epsilon X^uQ/P$. The polynomials $Q,P$ have respectively one
and two zeros inside the circle, so the winding is $u-1$. Each branch
crosses transversely and coincident crossings contribute their full
multiplicity by local factorization. Hence the count is exactly
\[
 rn-u+1=d_n-2.
\]
This argument requires no global labeling of the branches.

\smallskip\noindent\textit{The remaining two roots.}
On a small closed disk about $\rho$ outside the unit circle,
$E_n=z^{-rn}H(z,z^n)$ converges with its derivative to $P$.
By Rouch\'e's theorem there is exactly one zero in the disk for large $n$. This simple zero near $\rho$ is real by conjugation. The mean value
theorem applied between that zero and $\rho$ gives the stated asymptotic,
since $E_n(\rho)\sim B_k(\rho)\rho^{-kn}$.
Reality and the fiber condition give the Laurent identity
\[
 X^{u+3}Y^rH(X^{-1},Y^{-1})=\epsilon H(X,Y).
\]
Indeed on the circle the two polynomials have identical root multisets
and the displayed leading coefficients agree. Thus the second off-circle
root is $\alpha_n^{-1}$. Both are simple. The ratio of consecutive
absolute errors tends to $\rho^{-k}<1$, proving eventual monotonicity
on the indicated side.

The monic minimal factor of $\alpha_n$ has nonzero integral constant
term of modulus one, since it divides $F_n$. It must contain the inverse
root by the product of moduli. Degree two is impossible for large $n$,
since then $\alpha_n+\alpha_n^{-1}$ would be an integer strictly between
two and three. At least one conjugate is therefore on the circle.
All remaining factors are cyclotomic by Kronecker's theorem.

\smallskip\noindent\textit{Period including multiplicities.}
The general torsion bounds of McKee and Smyth \cite[Theorem 8 and Corollary 9]{every} apply once positive-dimensional torsion cosets have been excluded. We give a direct argument here. A torsion point is a pair of roots of unity.
At a torsion point $(\xi,\eta)$ of $H=0$, partition the evaluated terms into minimal vanishing sums, meaning nonempty zero sums with no proper nonempty zero subsum. Call the parts blocks. Coefficient signs may be absorbed into the roots of unity since every block has size at least two and the prime product below is even. By Mann's theorem \cite{Mann}, ratios of monomial values in a block have orders dividing $B$, the product of primes at most the support size of $H$. If the within-block exponent differences span rank one, choose their primitive direction. On the entire translate where that monomial has the same torsion value, every block still vanishes. Extend the primitive direction to a lattice basis, making that monomial the first coordinate. Each coefficient in the other coordinate then vanishes at the specified root of unity. Its minimal cyclotomic polynomial divides every coefficient after clearing Laurent powers, hence divides $H$ in these coordinates. Irreducibility and the nonassociate ends exclude this. Rank zero is impossible. A pair of differences with determinant $\delta\ne0$ therefore gives $\xi^{B|\delta|}=\eta^{B|\delta|}=1$ by the adjugate identity. Take $L$ a common multiple over the finite nonzero determinants. We call $L$ a torsion period. Only the first-coordinate orders actually need to divide $L$. This integer depends on $H$ alone.
For each such coordinate $\xi$ and $n>M$, transversality gives
\[
 \operatorname{ord}_{z=\xi} F_n
 =\operatorname{mult}_{Y=\xi^n}H(\xi,Y),
\]
with zero allowed. This depends only on $n\bmod L$ and is at most $r$.
Every root of unity of $F_n$ arises in this way. This proves periodicity
of the full monic correction.
\end{proof}

The sign condition cannot be inferred from the circle fibers alone. For $H=PY+Q$ one has $B_1(\rho)=Q(\rho)<0$, so the approach is from above. Irreducibility also matters. The product $(PY-Q)(Y-1)$ has all the required circle roots in $Y$, but its specialization contains $z^n-1$, of unbounded degree. Periodicity concerns the correction for the selected irreducible factor.

\section{Finite representation of a bounded class}\label{families}
Write $w$ for either $\kappa$ or $\ell$. A witness for $S$ is a product $SC$ with $C$ cyclotomic. Its cost in the two cases is respectively its support size or its length. We first show how to retain the cost of a chosen witness while varying the exponent in $H$.

\begin{lemma}\label{transfercap}
In Proposition~\ref{core}, $B_k(\rho)>0$ for the extracted $H$. For every sufficiently large integer $n$, the polynomial $S_{H,n}$ has a witness with the same list of nonzero coefficients as $F$ up to order and a common sign. In particular the support and length of the chosen witnesses on the extracted subsequence are both preserved.
\end{lemma}
\begin{proof}
By Proposition~\ref{core} and uniqueness in Theorem~\ref{allspec}, the exterior roots of $S_{H,n_i}$ lie below $\rho$. Hence $B_k(\rho)>0$ and the whole late tail lies below $\rho$.

Choose one late $i$ such that the evaluation separates all terms of $F$ and all terms of $J$. Hold $\mathbf v=\mathbf v_i$ fixed and vary $n$ in
\[
 (X,Y,\mathbf T)=(z,z^n,z^{\mathbf v}).
\]
Within either polynomial, the exponent difference of any two distinct terms is affine in $n$ and nonzero at $n_i$. Thus each pair collides at most once. Outside a finite set both lists remain separated. The functional $(1,n,\mathbf v)$ is primitive, so Lemma~\ref{zeroJ} makes the specialized $J$ a cyclotomic product up to a Laurent unit, even if the order of its terms has changed. Theorem~\ref{allspec} gives the required factorization of $H(z,z^n)$. Normalizing the specialized $F$ proves the claim.
\end{proof}

\begin{proof}[Proof of Theorem~\ref{cover}]
Consider all pairs $(H,n_H)$ for which $H$ is eligible, $B_k(\rho)>0$, and every $n\ge n_H$ gives a minimal Salem factor below $\rho$ satisfying the chosen cap. This set is countable. No decision procedure for membership is required.

Suppose no finite sublist covers all but finitely many inputs with $w(S)\le s$. Enumerate the pairs and at step $i$ choose a distinct input outside the first $i$ tails, or outside the whole list if it is shorter. Choose a witness of cost at most $s$ for each input. In either case it has at most $s$ terms. Proposition~\ref{core} gives a fixed $H$ on a subsequence with $n_i\to\infty$. By Lemma~\ref{transfercap} some pair with this $H$ belongs to the enumeration. Eventually both its position in the list and its starting exponent have been passed. This contradicts the choice of the inputs.
\end{proof}

The choice of a polynomial from a sequence is subsequential. The passage to all exponents for that polynomial uses the circle count and the separate argument of Lemma~\ref{transfercap}. We may increase the thresholds of the selected families at the cost of adding finitely many exceptions. Thus every assertion valid for all sufficiently large $n$ for each fixed $H$ can be used simultaneously on this finite list. This does not require an a priori bound on the complexity of $H$.
\section{A positive interlacer on the minimal trace polynomial}\label{positive}
\begin{prop}\label{converse}
For each positive integer $s$ there is a finite $T(s)$ such that $\kappa(S)\le s$ implies $\tau(g)\le T(s)$ for $1<\alpha<\rho$. For each fixed eligible $H$ with $B_k(\rho)>0$, the minimal trace polynomial of $S_{H,n}$ admits a strict integral interlacer of leading coefficient exactly $r$ for every sufficiently large $n$.
\end{prop}

\subsection{Signs of the residues}
Fix such an $H$ and choose a torsion period $L$ as in Section~\ref{special}. Write $S=S_{H,n}$, let $g$ denote its trace polynomial and put $D_n(z)=H(z,z^n)$ and let $\alpha_n$ denote the exterior root. Consider the partial logarithmic derivative
\[
 R(z)=\frac{z^n H_Y(z,z^n)}{D_n(z)}.
\]
Here $H_Y$ denotes the derivative in $Y$ before specialization. Thus a root of the specialized polynomial contributes according to how quickly the phase $nt$ crosses a root of the fiber.

In a phase chart from Section~\ref{special}, $R$ is the sum of $z^n/(z^n-e^{i\phi_a})$ over the branches. For $n>\sup|\phi'_a|$ each crossing gives a simple pole of $R\,dz/z$ with residue $1/(n-\phi'_a)>0$. Simultaneous crossings add. Hence multiplicity in $D_n$ is at most $r$ and the differential still has only simple circle poles.

Put $E_n=z^{-nr}D_n$. By Theorem~\ref{allspec}, $\alpha_n-\rho\sim-B_k(\rho)\rho^{-kn}/P'(\rho)$ and $E_n'(\alpha_n)\to P'(\rho)>0$. At the exterior root the residue is
\[
 \operatorname{res}_{\alpha_n}R\,dz/z=
 -\frac{\sum_{j=1}^r jB_j(\alpha_n)\alpha_n^{-jn}}{\alpha_nE_n'(\alpha_n)}<0
\]
eventually. Earlier indices contribute $O(\rho^{-kn}\alpha_n^{-jn})$ since their coefficients vanish at $\rho$, and $n|\rho-\alpha_n|\to0$. The sign would reverse for approach from above.

\subsection{Descent to the trace variable}
\begin{proof}[Proof of Proposition \ref{converse}]

Set $\Omega_L =2-z^L-z^{-L}$ and $T=1-z^L$. The function $\Omega_L$ is strictly positive at every point on the unit circle of infinite order, negative at real positive points different from 1 and zero at the torsion poles of $R$. The preceding simple-pole calculation is essential. We never claim that the entire torsion divisor divides $\Omega_L$.

Logarithmic differentiation in $Y$ of the reversal identity in Theorem~\ref{allspec} gives $R(1/z)=r-R(z)$. Hence residues of $\Omega_L R\,dz/z$ are equal at inverse lifts, since inversion changes the differential to itself minus $r\Omega_L\,dz/z$, regular at nonzero finite points.

Let $x=z+z^{-1}$. The expression $A=g(x)\Omega_L R$ is Laurent polynomial since $g$ cancels the simple Salem poles and $\Omega_L$ removes the others. It is integral by exact division after clearing monomials, since $D_n$ has unit top coefficient for large $n$. The expression $A-rg(x)T$ is antisymmetric under inversion, as $T(z)+T(1/z)=\Omega_L(z)$. Every integral antisymmetric Laurent polynomial is an integral sum of $z^j-z^{-j}$, each divisible by $z-z^{-1}$ with quotient in $\mathbb Z[x]$. Thus
\[
 h(x)=\frac{A-rg(x)T}{z-z^{-1}}\pmod{g(x)}
\]
is integral, with the right side interpreted as the remainder after division by the monic $g$. If $J(x)$ is the quotient in that division, then $dx=(z-z^{-1})\,dz/z$ gives
\[
 \frac{h(x)}{g(x)}\,dx=\Omega_L R\,\frac{dz}{z}-rT\,\frac{dz}{z}-J(x)\,dx .
\]
The last two terms are regular at the Salem roots and the trace map is unramified there since $dx/dz=1-z^{-2}\ne0$. Thus each $h(y)/g'(y)$ equals the positive residue at either lift of $y$. This argument uses no division by two in the integer ring.

Choose $c_H$ larger than the difference between the largest and smallest $X$ exponents in $H$. Then $R=O(z^{n-c_H})$ at zero and $R=r+O(z^{-n+c_H})$ at infinity. These orders follow by factoring out the bottom and top terms respectively, with the bottom term absent from $YH_Y$. The torsion period $L$ has already been fixed in terms of $H$. Take $n>L+c_H$ so multiplication by $\Omega_L$ leaves the error terms vanishing at the respective ends. Then $\Omega_L R\,dz/z$ has zero residue at zero and residue $-2r$ at infinity. The remaining residues sum to $2r$ and occur in inverse pairs. Therefore
\[
 \sum_{g(y)=0}\frac{h(y)}{g'(y)}=r.
\]
By interpolation this is the coefficient of $x^{d-1}$. Positivity gives strict interlacing by alternating signs at consecutive trace roots. We have $\tau(g)\le r$, with no assertion of equality for the minimum.

Apply Theorem~\ref{cover} to the support cap $s$. On each of the finitely many selected tails the preceding construction applies after a threshold depending on $H$ and its fixed period. Use the maximum of the corresponding $r$'s and enlarge the bound to cover the exceptions and finite initial segments, using $g'$ for each of these. This gives $T(s)$.
\end{proof}

\subsection*{A finite descent and the choice of period}
For $H(X,Y)=P(X)Y-Q(X)$ at $n=16$, direct multiplication gives
\[
 \begin{aligned}
 z^{16}P-Q&=C S, & C&=(z-1)(z^2+z+1)(z^4-z^2+1),\\
 S&=z^{12}-z^8-z^7-z^6-z^5-z^4+1, &
 g&=x^6-6x^4+8x^2-x-1 .
 \end{aligned}
\]
Modulo two, $g$ becomes $x^6+x+1$, with no linear factor and nonzero remainders modulo the irreducible quadratic and both irreducible cubics. The signs of $g$ at
\[
 -2,\ -\sqrt3,\ -1,\ 0,\ 1,\ \sqrt3,\ 2,\ \rho+\rho^{-1}
\]
are $+,-,+,-,+,-,-,+$, the last by evaluation of $CS$ at $\rho$. Thus $S$ is minimal as in Example~\ref{ex}.

The least period clearing the torsion roots of this specialization is $12$. The descent gives $h_{12}=x(x^2-1)(x^2-3)$. Indeed $(z-z^{-1})h_{12}(z+z^{-1})=z^6-z^{-6}$, and multiplying the descent congruence by $z^{18}C(z)(z-z^{-1})$ reduces it to
\[
 (2z^{12}-z^{24}-1)z^{16}P\equiv C(z)(z^{24}-z^{12})\pmod S,
\]
verified by division. The cancelled factors are invertible modulo $S$ over $\Q$. The signs above give strict interlacing.

Doubling the period still kills all torsion poles. Since $\Omega_{24}=(2+z^{12}+z^{-12})\Omega_{12}$, reduction gives
\[
 h_{24}\equiv(2+C_{12})h_{12}\pmod g,\qquad
 h_{24}=6x^5+11x^4-12x^3-19x^2+6x+2 .
\]
The multiplier is positive at every trace root since no Salem lift satisfies $z^{12}=-1$. Both interlace, yet the second leading coefficient is six although $\deg_Y H=1$. The order of quantifiers in Proposition~\ref{converse} matters. Fix the period first and then take the specialization exponent sufficiently large.

\section{Uniformity on a family}\label{uniform}
\begin{proof}[Proof of Theorem \ref{main}]
By Section~2, bounded $\sigma_*$ implies uniform tameness. Corollary~\ref{global} takes uniform tameness to bounded $\kappa$, and Proposition~\ref{converse} takes bounded $\kappa$ to bounded $\tau$. The inequalities of Section~1 place each of $\sigma,\tau_*$ between $\sigma_*$ and $\tau$. This proves equivalence of (1)--(6). Equation~\eqref{length} gives (7), and (8) implies (7) by using the common multiplier up to sign. Proposition~\ref{acc} with $e=0$ gives finiteness away from $\rho$, and Corollary~\ref{global} gives the degree bound. It remains to verify uniformity and derive (8).

To make the dependence explicit, fix one invariant and apply the argument to the entire set of inputs on which it is at most $B$. For (8) take the union over all $L,a$ subject to the length bound $B$. Every member of this union has $\kappa\le B$ by integrality, so we can use the bound for the entire support class. The resulting bound for $D/N$ is uniform over all subfamilies of the chosen set. Taking the maximum over the eight conditions gives one $K_B$. Fix $1<\alpha_0<\rho$. For $\alpha\ge\alpha_0$ the mean value theorem and $P'(x)\ge2$ on $[1,\rho]$ give
\[
 \rho-\alpha\le |P(\alpha)|/2=\alpha^{-N}/2
 \le \tfrac12\exp(-D\log(\alpha_0)/K_B).
\]
Enlarge the multiplicative constant for the finite complement.

For (8) use the finite representation of the class $\kappa\le s$. Choose $L$ divisible by the periods $L_H$ of the selected tails and $a$ at least the largest $r$, taking both to be one for an empty list. By Theorem~\ref{allspec} each correction $C=C_{H,n\bmod L_H}$ divides $(1-z^L)^a$ up to sign, since all its roots have order dividing $L$ and multiplicity at most $r$. Hence
\[
 \|(1-z^L)^a S_{H,n}\|_1
 \le \|H\|_1\left\|\frac{(1-z^L)^a}{C}\right\|_1.
\]
Here specialization cannot increase length. There are only finitely many right sides. The same multiplier on the finitely many exceptions requires at most a finite increase of the bound. This proves (8).
\end{proof}

\begin{cor}\label{variants}
For each fixed $1\le p<\infty$, the conditions of Theorem \ref{main} are equivalent to boundedness of $\inf_C\|SC\|_p$. For $p=2$ one may equally use the boundary $L^2$ norm on $\T$. Another equivalent condition is existence of representations \eqref{row} of bounded cost throughout the family.
\end{cor}
\begin{proof}
Every nonzero integral coefficient contributes at least one to the $p$th power of the norm. Conversely the common multiplier bounds the absolute coefficient sum and hence all these norms. Parseval gives the boundary formulation. The row criterion follows from Corollary \ref{global} and interpolation, together with Poisson absorption. The bilateral witness can be constructed from a positive interlacer of $g$. There is no assertion that a prescribed sequence in \eqref{tame} extends to that witness.
\end{proof}

The common multiplier can control an infinite family even when the initially supplied cofactors have unbounded degree. For instance, multiplying any one sparse witness by $z^M-1$ with $M$ larger than its degree doubles the support size while introducing all $M$th roots of unity. The proof replaces the witness before controlling the torsion. 

In Example \ref{ex}, $H=PY-Q$ has $r=1$, and the only torsion root of $H(z,z^8)$ is $1$. With $L=1$, direct substitution in the descent formula gives $z^4+z^{-4}-z-z^{-1}=x^4-4x^2-x+2$, exactly the interlacer in that example.

\section{Periodic offsets and the two minima}\label{offsetsection}
\subsection{Rational slopes and periodic offsets}
The two estimates in Theorem~\ref{allspec} separate the effect of the moving exponent from the loss of degree to cyclotomic factors.

\begin{cor}\label{slopes}
For a fixed eligible $H$ with $B_k(\rho)>0$, let $D_n^{\rm min}=\deg S_{H,n}$ and let $\alpha_n$ be its Salem root. Then
\begin{align}
 D_n^{\rm min}-\frac rkN(\alpha_n)
   &=\delta_{H,n\bmod L_H}+o(1),\label{offset}\\
 \delta_{H,b}&=3-u-\deg C_{H,b}+\frac rk\log_\rho|B_k(\rho)|.\notag
\end{align}
For any fixed bound in one of the eight conditions of Theorem~\ref{main}, there is a nonempty finite set $\mathcal A$ of pairs $(q,\delta)\in(\Q\cap[1,\infty))\times\R$ such that
\[
 \min_{(q,\delta)\in\mathcal A}|D-qN(\alpha)-\delta|\longrightarrow0
 \qquad(D\to\infty)
\]
uniformly on the class. In particular the vertical distance from $(N(\alpha),D)$ to the nearest of the lines of slope $q$ through the origin is bounded on the whole class.
\end{cor}
\begin{proof}
By Theorem~\ref{allspec} and Taylor expansion at $\rho$,
\[
 |P(\alpha_n)|=|B_k(\rho)|\rho^{-kn}(1+o(1)).
\]
Since $n|\rho-\alpha_n|\to0$, also $n(\log\rho/\log\alpha_n-1)\to0$. Hence
\[
 N(\alpha_n)=kn-\log_\rho|B_k(\rho)|+o(1).
\]
Subtraction from the degree formula gives \eqref{offset}. We have $1\le k\le r$.

Apply Theorem~\ref{main} to the entire class defined by the chosen bound to get one support cap. For condition (8) the length bound itself is a support cap even if the parameters of the multiplier vary. Apply Theorem~\ref{cover} and take all pairs $(r/k,\delta_{H,b})$ from its finite list, adjoining $(1,0)$ if the list is empty. For any tolerance, \eqref{offset} fails to achieve it at only finitely many indices of each tail. The degrees of these inputs and of the exceptions are bounded. Above this bound the same tolerance holds throughout the class. The finitely many offsets are bounded, and the remaining finitely many errors can be absorbed into the distance bound.
\end{proof}
\run{Why the bounded error is needed}
Return to $W_n=Q-z^nP$. For large $n$ let $S_n^{\rm min}$ denote the minimal factor of its Salem root $\alpha_n$, and put $D_n^{\rm min}=\deg S_n^{\rm min}$. The family has $\kappa\le6$. We have $N(\alpha_n)=n-4+o(1)$ by Section~\ref{expand}. Take a torsion period $L$ from Section~\ref{special} for $H=PY-Q$. The set of roots of unity of $W_n$ depends only on $n\bmod L$, since every such root has order dividing $L$. The roots on the circle are simple for all sufficiently large $n$ by the phase calculation. At $n=8$ and $16$ the factorizations in Example~\ref{ex} and Section~\ref{positive} give cyclotomic parts of degrees $1$ and $7$, respectively, each square-free. Since the full degree is $n+3$,
\[
 D_n^{\rm min}-N(\alpha_n)\longrightarrow
 \begin{cases}
  6 & (n\equiv8\pmod L),\\
  0 & (n\equiv16\pmod L).
 \end{cases}
\]
In both progressions $D_n^{\rm min}/N(\alpha_n)\to1$. Thus for any finite set of slopes only the slope one can give bounded error along either progression. The first progression rules out replacing the bounded error by $o(1)$, and the two together rule out a single limiting intercept at slope one.

\subsection{Intersections of families}
The correction in Theorem~\ref{allspec} describes a particular specialization. To determine when a shorter witness exists, we compare the family with all the families admitted by a smaller bound.

\begin{cor}\label{minperiod}
For every eligible $H$ with $B_k(\rho)>0$, the sequences $\kappa(S_{H,n})$ and $\ell(S_{H,n})$ are eventually periodic.
\end{cor}
\begin{proof}
For two such tails indexed by $n,m$, let their first nonvanishing
indices be $k,h$. If their Salem roots agree, the asymptotic in
Theorem~\ref{allspec} gives $kn-hm=O(1)$, uniformly after discarding initial
terms. Both sequences are strictly increasing eventually. For each
possible integer difference, the integer solutions to the linear equation, if nonempty, form a ray
$n=n_0+ap$, $m=m_0+bp$ with positive integral steps and $p\ge0$,
after imposing the two lower bounds on indices.

On one ray use an independent variable $T$ in place of $z^{-p}$.
The first equation becomes
\[
 P(z)+\sum_{j=1}^r B_j(z)z^{-jn_0}T^{aj}=0 .
\]
The second has the analogous form with $m_0,b$ and the coefficients of the second polynomial. Each has a unique analytic solution
$z=f_i(T)$ near $(\rho,0)$ by $P'(\rho)\ne0$. If infinitely many
coincidences occur, their common roots $z_p$ give
$f_1(z_p^{-p})=f_2(z_p^{-p})$ at nonzero arguments tending to zero.
These arguments have infinitely many distinct values, so the identity theorem gives equality of the germs. For every sufficiently large $p$, insert the
first root $z_p$ and $T=z_p^{-p}$ into the second equation. Theorem~\ref{allspec}
gives equality with the second root by uniqueness outside the circle.
Thus each ray contributes either finitely many coincidences or a full
tail. Projecting to $n$ gives an eventually periodic set.

For a fixed positive integer cutoff apply Theorem~\ref{cover} to the corresponding cost
class. Its exceptions affect finitely many indices by strict increase.
Membership in the class is therefore eventually periodic by the preceding
comparison with each of its finitely many tails. Both costs are at most
the coefficient length of $H$ by specialization, so finitely many
cutoffs recover the exact values.
\end{proof}

The argument does not identify the periods of the minima with the period of the cyclotomic correction. It also leaves open whether these minima are always eventually constant.
\subsection*{The upper endpoint and the gap question}
The restriction on the endpoint in the accumulation conclusion is essential. Consider the classical family with Pisot polynomial $z-2$ in \cite[Theorem 2]{short}. For $n\ge4$ put
\[
 F_n=z^n(z-2)+1-2z .
\]
There is a root $\alpha_n>2$ since $F_n(2)=-3$. On $|z|=r$ for $r>1$ sufficiently close to one,
\[
 \frac{|1-2z|^2}{|z-2|^2}
 \le 1+\frac{3(r^2-1)}{(2-r)^2}<r^{2n}.
\]
For the strict inequality subtract one, divide by $r^2-1$ and let $r$ decrease to one, using $3<n$. Rouch\'e gives $n$ roots inside every such circle. Thus $\alpha_n$ is the sole exterior root, and reciprocity gives a single interior root. As before the monic unit factor containing $\alpha_n$ contains both. Since
\[
 0<\alpha_n-2=(2\alpha_n-1)\alpha_n^{-n}<2^{2-n},
\]
the trace lies strictly between two and three. The factor is therefore Salem and the remaining factors are cyclotomic. The displayed identity also gives distinct $\alpha_n$ converging to two. Thus four terms suffice for a cyclotomic multiple along a sequence with a different Pisot limit. This example concerns the prescribed accumulation point only.

It remains open whether all Salem numbers in $1<\alpha<\rho$ are uniformly tame. A sequence tending to one would force $\sigma_*,\sigma,\tau_*,\tau,\kappa$ and $\ell$ all to tend to infinity, even with unrestricted auxiliary degree in the augmented problems. The argument gives no converse from a gap alone.

\section*{Use of generative AI.} OpenAI’s ChatGPT and Codex were used extensively in this research. They helped formulate conjectures, proposed proof strategies, drafted substantial portions of the proofs and exposition, and assisted with literature searches, computational examples, and checks for gaps in the arguments. The author takes full responsibility for the mathematical claims, proofs, and references in this paper.

\end{document}